\documentclass[12pt]{amsart}
\usepackage[utf8]{inputenc}
\usepackage[T1]{fontenc}
\usepackage{lmodern}
\usepackage{amsmath,amssymb,amsthm,mathtools}
\usepackage[a4paper,margin=2.8cm]{geometry}
\usepackage{array,tabularx,multirow,tabularray}
\usepackage{enumitem}
\usepackage{microtype}
\usepackage{xcolor}
\usepackage[colorlinks=true,linkcolor=blue!50!black,citecolor=blue!50!black,urlcolor=blue!50!black]{hyperref}

\newcommand{\D}{\mathbb{D}}
\newcommand{\C}{\mathbb{C}}
\newcommand{\N}{\mathbb{N}}
\newcommand{\Z}{\mathbb{Z}}
\newcommand{\Q}{\mathbb{Q}}
\newcommand{\R}{\mathbb{R}}
\newcommand{\T}{\mathbb{T}}
\newcommand{\Hol}{\operatorname{Hol}}

\newcommand{\W}{W_{m,\varphi}}
\newcommand{\iter}[1]{\varphi^{[#1]}}
\newcommand{\one}{\mathbf{1}}

\newcommand{\sbt}{\,\begin{picture}(-1,1)(-1,-3)\circle*{3}\end{picture}\ ~}

\numberwithin{equation}{section}
\theoremstyle{plain}
\newtheorem{theorem}{Theorem}[section]
\newtheorem{lemma}[theorem]{Lemma}
\newtheorem{proposition}[theorem]{Proposition}
\newtheorem{corollary}[theorem]{Corollary}
\newtheorem*{mainthm}{Main Theorem}
\theoremstyle{definition}
\newtheorem{definition}[theorem]{Definition}
\newtheorem{example}[theorem]{Example}
\theoremstyle{remark}
\newtheorem{remark}[theorem]{Remark}

\begin{document}
\renewcommand{\labelitemi}{\sbt}

\title{Linear dynamics of weighted composition operators on $\Hol(\D)$}

\author{Isabelle Chalendar}
\address{Université Gustave Eiffel, LAMA (UMR 8050), 5 boulevard Descartes, Champs-sur-Marne, 77454 Marne-la-Vallée Cedex~2, France}
\email{isabelle.chalendar@univ-eiffel.fr}

\author{Lucas Oger}
 \address{Université Gustave Eiffel, LAMA (UMR 8050), 5 boulevard Descartes, Champs-sur-Marne, 77454 Marne-la-Vallée Cedex~2, France}
\email{lucas.oger@univ-eiffel.fr}


\begin{abstract}
    Let $\varphi$ be a holomorphic self-map of the unit disc $\D$ and let $m\in\Hol(\D)$. We study when the weighted composition operator $\W f = m\,(f \circ \varphi)$ is cyclic, supercyclic or hypercyclic on the Fréchet space $\Hol(\D)$. We give a complete answer to this question. \medskip
    
    Most proofs rest on a factorisation $m=c\,(\kappa-a)^{\varepsilon}F / (F\circ\varphi)$, where $\kappa$ is a linearising coordinate of $\varphi$, $\varepsilon \in \{0,1\}$ and $F$ has no zero. Finding $F$ amounts to solving the functional equation $v - v \circ \varphi = g$. For non-elliptic symbols, this follows from the surjectivity of $C_\varphi-I$ on $\Hol(\D)$.
    Elliptic automorphisms of finite order require a matrix-valued model and a holomorphic field of cyclic vectors.
\end{abstract}

\maketitle

\section{Introduction}\label{sec:intro}

Let $\Hol(\D)$ be the space of holomorphic functions on the unit disc $\D$, with the topology of uniform convergence on compact subsets; it is a separable Fréchet space. For holomorphic maps $\varphi : \D \to \D$ and $m : \D \to \C$, the \emph{weighted composition operator} with symbol $\varphi$ and weight $m$ defined by
\[ \W f = m \, (f \circ \varphi), \qquad f \in \Hol(\D), \]
is a continuous linear operator on $\Hol(\D)$. When $m \equiv 1$, it is the composition operator $C_\varphi$. When $\varphi = \mathrm{id}$, we recover the multiplication operator $M_m$. \medskip

A continuous linear operator $T$ on a Fréchet space $X$ is
\begin{itemize}
    \item \emph{cyclic} if there is $f \in X$ such that $\operatorname{span}\{T^{n}f : \ n \ge 0\}$ is dense in $X$,
    \item \emph{supercyclic} if there is $f \in X$ such that $\{\lambda T^{n} f : \ \lambda \in \C, \ n \ge 0\}$ is dense,
    \item \emph{hypercyclic} if there is $f \in X$ such that $\{T^{n} f : \ n \ge 0\}$ is dense.
\end{itemize}

Hypercyclicity implies supercyclicity, which implies cyclicity. We refer to \cite{BM, GP} for background on linear dynamics. The dynamics of composition operators on $\Hol(\D)$ is well understood. Grosse-Erdmann and Mortini proved that $C_\varphi$ is hypercyclic on $\Hol(\D)$ if and only if $\varphi$ is injective and has no fixed point in $\D$ \cite[Thm~3.21]{GM}. Bès studied the hypercyclicity of weighted composition operators on spaces of holomorphic functions \cite{B, BF}. The second author studied the linear dynamics of multiplication and composition operators on $\Hol(\D)$ \cite{O,T}, and spectral properties of the operators $\W$ induced by rotations were obtained in \cite{ABCC}. \medskip

The aim of this paper is to determine when the operator $\W$ is cyclic, supercyclic or hypercyclic on the space $\Hol(\D)$.

\subsection{Classification of the symbols}\label{subsec:classification} \;

Using the Denjoy-Wolff theorem, a holomorphic self-map $\varphi$ of $\D$ falls into one of the two following kinds.
\begin{itemize}
    \item If $\varphi$ has a fixed point in $\D$, it is unique and we say that $\varphi$ is \emph{elliptic}.
    \item Otherwise, we say that $\varphi$ is \emph{non-elliptic}. In this case, the iterates of $\varphi$ converge locally uniformly to a point of the unit circle.
\end{itemize}

An elliptic automorphism of $\D$ is conjugate, by an automorphism, to a rotation $R_\theta : z \mapsto e^{i\theta}z$, with $\theta \in [0, 2\pi)$. It has finite order if and only if $\theta/2\pi \in \Q$. The answer to our questions depends on which of the following four classes contains $\varphi$:
\begin{enumerate}[label=(\roman*)]
    \item $\varphi$ is elliptic and is not an automorphism,
    \item $\varphi$ is an elliptic automorphism of finite order, conjugate to $R_\theta$ with $\theta/2\pi \in \Q$,
    \item $\varphi$ is an elliptic automorphism, conjugate to $R_\theta$ with $\theta/2\pi\notin\Q$,
    \item $\varphi$ is non-elliptic, whether or not it is an automorphism.
\end{enumerate}

This paper gives complete answers for the classes (i), (ii) and (iv).
For class (iii), we consider angles $\theta$ such that $|1 - e^{in\theta}|^{1/n} \to 1$ as $n \to \infty$. This arithmetic condition holds for almost every $\theta$, in particular when $\theta/2\pi$ is a Diophantine number or a Brjuno number (Remark~\ref{rem:arith}).

\subsection{Easy reductions}\label{subsec:reductions} \;

If $\varphi$ is not injective, or if $m$ has at least two zeros in $\D$ counted with multiplicity, then the closure of the range of $\W$ has codimension at least two, and $\W$ is not cyclic (Proposition~\ref{prop:noncyclic}). If $m$ has a zero, the range of $\W$ is contained in a closed hyperplane, and $\W$ is not supercyclic (Proposition~\ref{prop:nonSC}). \medskip

These facts hold for every symbol $\varphi$. We may therefore restrict our attention to an \emph{injective} symbol $\varphi$ and a weight $m$ that either has \emph{no zero} or has \emph{exactly one zero, which is simple}.

\subsection{Main result} \;

Our results are summarised in the following theorem and in Table~\ref{tab:summary} below.

\begin{mainthm}
    Let $\varphi : \D \to \D$ and $m : \D \to \C$ be holomorphic, with $m \not\equiv 0$.
    \begin{enumerate}[label=\textup{(\alph*)}]
        \item If $\varphi$ is not injective, or if $m$ has at least two zeros in $\D$ counted with multiplicity, then the operator $\W$ is not cyclic.
    \end{enumerate}
    
    Assume now that $\varphi$ is injective and that $m$ has at most one simple zero.
    
    \begin{enumerate}[label=\textup{(\alph*)},resume]
        \item If $\varphi$ is non-elliptic and $m$ has no zero, then $\W$ is similar to $C_\varphi$. \\ In particular, it is hypercyclic.
    
        \item If $\varphi$ is non-elliptic and $m$ has one simple zero, then $\W$ is cyclic and not supercyclic. Moreover, let $X_Z$ be the closed invariant subspace of functions vanishing on the backward orbit of the zero of $m$. Then $\W|_{X_Z}$ is hypercyclic, and the operator induced on the quotient is a weighted forward shift. \smallskip
    
        \item If $\varphi$ is elliptic, then $\W$ is not supercyclic. \\ Moreover, if $\varphi$ is not an automorphism, then $\W$ is cyclic. \smallskip
        
        \item Let $\varphi$ be an elliptic automorphism of finite order. Write $\varphi = \psi \circ R_\theta \circ \psi^{-1}$, where $\psi$ is an automorphism of $\D$ and $\theta/2\pi = p/q$ in lowest terms. Let $\widetilde m = m \circ \psi$, and let $\nu \in \Hol(\D)$ be defined by
        \[ \nu(z^{q}) = \prod_{k=0}^{q-1} \widetilde m(e^{ik\theta} z). \]
        Then $\W$ is cyclic if and only if $\nu$ is injective. In particular, if $\varphi = \mathrm{id}$, then $\W = M_m$ is cyclic if and only if $m$ is injective. \smallskip

        \item Let $\varphi$ be an elliptic automorphism with fixed point $\beta \in \D$ and $\varphi'(\beta) = e^{i\theta}$, where $\theta/2\pi \notin \Q$ and $\lim|1-e^{in\theta}|^{1/n} = 1$. Then $\W$ is cyclic and not supercyclic. If moreover $m$ has no zero, then $\W$ is similar to $m(\beta) \, C_\varphi$, and its cyclic vectors form a dense $G_\delta$-subset of $\Hol(\D)$, described explicitly in Theorem~\ref{thm:irrational}.
    \end{enumerate}
\end{mainthm}

\begin{table}[ht]
    \centering
    \small
    \renewcommand{\arraystretch}{1.4}
    \newcolumntype{Y}{>{\raggedright\arraybackslash}X}

    \setlist[itemize]{leftmargin=*, nosep, after=\vspace{-\baselineskip}, before=\vspace{-0.5\baselineskip}}

    \begin{tblr}{
        hlines, vlines,
        colspec = {Q[c,m,3.2cm] Q[l,m,3.2cm] Q[l,m,3.5cm] Q[l,m,3.2cm]},
        row{1} = {halign=c, font=\bfseries},
        column{1} = {halign=c, font=\bfseries},
        row{2} = {ht=0.8cm},
        row{3} = {ht=1.8cm},
        row{4} = {ht=1.3cm},
        row{5} = {ht=2.3cm},
      }
        & $\boldsymbol{m}$ with no zero
        & $\boldsymbol{m}$ with one simple zero
        & $\boldsymbol{m}$ with at least two zeros \\

        Class (i)
        & \SetCell[c=2]{c} Theorem \ref{thm:elliptic-nonaut}: cyclic, not supercyclic
        &
        & \SetCell[r=4]{c} Proposition \ref{prop:noncyclic}:\newline
        not cyclic \\

        Class (ii)
        & \SetCell[c=2]{m, wd=7cm} \; \vspace{-0.8cm}
        
        \hspace{1.3cm} Theorem \ref{thm:rational}: \bigskip
        \begin{itemize}[leftmargin=1.8cm]
          \item cyclic $\iff \nu$ injective,
          \item never supercyclic
        \end{itemize}
        & & \\

        Class (iii), $\boldsymbol{|1 - e^{in\theta}|^{1/n} \to 1}$
        & \SetCell[c=2]{c} Theorem \ref{thm:irrational}: cyclic, not supercyclic
        & \\

        Class (iv)
        & \; \vspace{-0.7cm} 
        
        \hspace{0.2cm} Theorem \ref{thm:nonelliptic}: \bigskip
        \begin{itemize}[leftmargin=0.8cm]
          \item hypercyclic
          \item similar to $C_\varphi$
        \end{itemize}
        & \; \vspace{-0.8cm} 
        
        Theorem \ref{thm:nonelliptic}: \bigskip
        \begin{itemize}
          \item cyclic
          \item not supercyclic
          \item hypercyclic on $X_Z$
        \end{itemize}
        &
    \end{tblr}
    
    \caption{Cyclicity of $\W$ for an injective symbol $\varphi$. \newline The function $\nu$ and the space $X_Z$ are defined in the Main Theorem.}
    \label{tab:summary}
\end{table}

Note that part (a) and the first assertion of part (d) also covers class (iii) without the arithmetic condition, and that only the hypercyclic cell contains supercyclic operators (Proposition~\ref{prop:nonSC}).

\subsection{Strategy of the proofs} \;

Weights with no zero and weights with one simple zero are treated simultaneously. Each class of symbols comes with a \emph{linearising coordinate}, that is, an injective function $\kappa \in \Hol(\D)$ and an affine map $\Phi(w) = \alpha w + \beta$ such that $\kappa \circ \varphi = \Phi \circ \kappa$.
\begin{itemize}
    \item In class (i), $\kappa$ is the Koenigs function (see Theorem \ref{thm:koenigs} for its definition) and $\Phi(w)  = \varphi'(z_*) \, w$, where $z_* \in \D$ is the unique fixed point of $\varphi$.
    \item In classes (ii) and (iii), after conjugation, $\kappa(z) = z$ and $\Phi(w) = e^{i\theta}w$.
    \item In class (iv), $\kappa$ is a solution of the Abel equation and $\Phi(w) = w+1$.
\end{itemize}

Suppose that there exist some $c \in \C \setminus \{0\}$, $a \in \C$, $\varepsilon \in \{0,1\}$ and $F \in \Hol(\D)$ zero-free such that
\begin{equation}\label{eq:factorisation-intro}
    m = c \, (\kappa-a)^{\varepsilon} \, \frac{F}{F\circ\varphi}.
\end{equation}
Then $\W$ is similar, via the multiplication operator $M_F$, to $c\,M_{(\kappa-a)^{\varepsilon}}C_\varphi$. This operator acts on polynomials in $\kappa$ through the affine map $\Phi$, and it is cyclic in classes (i), (iii) and (iv) (Proposition~\ref{prop:model}). \medskip

Finding $F$ amounts to solving the equation $v - (v \circ \varphi) = g$ in $\Hol(\D)$.
\begin{itemize}
    \item In class (i), it is solved by an explicit series, since the iterates of $\varphi$ converge geometrically to the fixed point (Lemma~\ref{lem:cohom-ell}). \medskip
    
    \item In class (iii), it is solved coefficientwise: the Taylor coefficients of $g$ are divided by $1-e^{in\theta}$, and the arithmetic condition ensures that the resulting series converges on $\D$ (Lemma~\ref{lem:cohom-rot}). The cyclic vectors are then described with the F.~and M.~Riesz theorem. \medskip
    
    \item In class (iv), we prove that $C_\varphi - I$ is surjective on $\Hol(\D)$ for every injective non-elliptic $\varphi$ (Corollary~\ref{cor:cohom-nonell}). The Abel function turns the equation into a difference equation on a domain invariant under $w\mapsto w+1$, which we solve with a $\bar\partial$-problem on a non-compact Riemann surface. \medskip
\end{itemize}

Class (ii) requires a different model. Since $\W^{\,q}$ is the multiplication by $\nu(z^{q})$, $\W$ becomes the multiplication by a holomorphic matrix function $A$ with $A(u)^{q} = \nu(u) I_q$. When $m$ has no zero, $A(u)$ has $q$ distinct eigenvalues at every point, and holomorphic eigenvectors give a cyclic vector. When $m$ has one zero, $A(u)$ is nilpotent at one point, and we build a holomorphic field of cyclic vectors from a Jordan chain at that point.

\subsection{Organisation of the paper} \;

Section~\ref{sec:prelim} gathers the tools from function theory and operator theory. It ends, in Subsection~\ref{subsec:model}, with the factorisation principle common to zero-free weights and to weights with one simple zero. \smallskip

Section~\ref{sec:obstructions} describes the similarities used throughout, and the obstructions to cyclicity and supercyclicity, which hold for every symbol. \smallskip

The factorisation principle is applied to elliptic symbols that are not automorphisms in Section~\ref{sec:elliptic-nonaut}, and to non-elliptic symbols in Section~\ref{sec:nonelliptic}. \smallskip

Section~\ref{sec:rotations} deals with elliptic automorphisms of finite order, and Section~\ref{sec:irrational} with elliptic automorphisms of irrational angle. \smallskip

Parts (a)--(c) of the Main Theorem are proved in Sections~\ref{sec:obstructions} and~\ref{sec:nonelliptic}, part (d) in Sections~\ref{sec:obstructions} and~\ref{sec:elliptic-nonaut}, part (e) in Section~\ref{sec:rotations} and part (f) in Section~\ref{sec:irrational}.

\section{Preliminaries}\label{sec:prelim}

This section gathers the notation and the classical results from function theory and operator theory used throughout the paper. It ends with the factorisation principle on which most of our cyclicity proofs rely. \medskip

For a holomorphic self-map $\varphi$ of $\D$, we write $\iter{0} = \mathrm{id}$ and $\iter{n+1} = \varphi \circ \iter{n}$. For $h \in \Hol(\D)$, $M_h$ denotes the operator of multiplication by $h$; if $h$ has no zero, $M_h$ is an isomorphism of $\Hol(\D)$ with inverse $M_{1/h}$. By induction,
\begin{equation}\label{eq:iterates}
    \W^{\,n}f = m_n \, (f \circ \iter{n}), \qquad
    m_n = \prod_{k=0}^{n-1} m \circ \iter{k} \qquad (n \ge 0).
\end{equation}
For $\theta \in \R$, $R_\theta(z) = e^{i\theta}z$. The Taylor coefficients of $g \in \Hol(\D)$ are denoted $g_n$, so that $g(z) = \sum_{n \ge 0} g_n z^n$. We write $\sigma_p(T)$ for the point spectrum of an operator $T$.

\subsection{Function theory} \;

We first recall the results on the iteration of holomorphic self-maps of $\D$ that underlie the classification of Subsection~\ref{subsec:classification}. When $\varphi$ has no fixed point in $\D$, the behaviour of its iterates is described by the Denjoy--Wolff theorem.

\begin{theorem}[Denjoy--Wolff, see {\cite[Chap.~5]{Sh}}]\label{thm:DW}
    Let $\varphi$ be a holomorphic self-map of $\D$ with no fixed point in $\D$. There is $\omega \in \partial \D$ such that $\iter{n} \to \omega$ uniformly on compact subsets of $\D$.
\end{theorem}

When $\varphi$ has a fixed point, which we may place at the origin, its iterates converge to this point, unless $\varphi$ is a rotation. We shall use the following quantitative form of this fact, which provides a geometric rate of convergence on compact subsets of $\D$.

\begin{lemma}[Schwarz-type estimate]\label{lem:schwarz}
    Let $\varphi$ be a holomorphic self-map of $\D$ with $\varphi(0) = 0$ which is not an automorphism. For every $r \in (0,1)$, there is $\delta \in (0,1)$ such that $|\iter{n}(z)| \le \delta^{n}|z|$ for all $n \ge 0$ and $|z| \le r$.
\end{lemma}

\begin{proof}
    The function $\psi(z) = \varphi(z)/z$ (with $\psi(0) = \varphi'(0)$) is holomorphic on $\D$ and satisfies $|\psi| \le 1$ by the Schwarz lemma. It is not a unimodular constant, since $\varphi$ is not a rotation, so $|\psi| < 1$ on $\D$ by the maximum principle. Let $\delta = \max_{|z|\le r}|\psi(z)| < 1$. Then $|\varphi(z)| \le \delta|z| \le r$ for $|z| \le r$. Hence, $\varphi$ maps $\overline{D}(0,r)$ into itself and the estimate follows by induction.
\end{proof}

In the same situation, the iterates of $\varphi$ are asymptotically linear: suitably normalised, they converge to the Koenigs function, which conjugates $\varphi$ to the multiplication by $\varphi'(0)$. This is the linearising coordinate that we use for elliptic symbols which are not automorphisms.

\begin{theorem}[Koenigs, see {\cite[Chap.~6]{Sh}}]\label{thm:koenigs}
    Let $\varphi$ be a holomorphic self-map of $\D$ with $\varphi(0) = 0$ and $\lambda = \varphi'(0)$, $0 < |\lambda| < 1$. The sequence $\iter{n}/\lambda^{n}$ converges uniformly on compact subsets of $\D$ to a function $K \in \Hol(\D)$ such that $K(0) = 0$, $K'(0) = 1$ and $K \circ \varphi = \lambda K$. If $\varphi$ is injective, $K$ is injective.
\end{theorem}

The last assertion follows from Hurwitz's theorem: $K$ is a locally uniform limit of injective functions and is not constant. \medskip

When $\varphi$ has no fixed point in $\D$, the multiplication by $\varphi'(0)$ is replaced by a translation, and the Koenigs function by a solution of the Abel equation. This provides the linearising coordinate for non-elliptic symbols.

\begin{theorem}[Abel equation, see {\cite[Thm~4.8]{Cow}}]\label{thm:abel}
    Let $\varphi$ be an injective holomorphic self-map of $\D$ with no fixed point in $\D$. There is an injective function $\sigma \in \Hol(\D)$ such that $\sigma \circ \varphi = \sigma + 1$. In particular, the simply connected domain $\Omega = \sigma(\D)$ satisfies $\Omega+1 \subset \Omega$, with equality if $\varphi$ is an automorphism.
\end{theorem}

We shall use the following consequence of Runge's theorem several times.

\begin{lemma}\cite{ACC}\label{lem:runge}
    Let $\kappa \in \Hol(\D)$ be injective. Then the set $\{P \circ \kappa : P \text{ polynomial}\}$ is dense in $\Hol(\D)$.
\end{lemma}

\begin{proof}
    The open set $\kappa(\D)$ is homeomorphic to $\D$, hence simply connected, so polynomials are dense in $\Hol(\kappa(\D))$ \cite[Thm~13.11]{Ru}. The map $g \mapsto g \circ \kappa$ is a topological isomorphism from $\Hol(\kappa(\D))$ onto $\Hol(\D)$, with inverse $f \mapsto f \circ \kappa^{-1}$, since $\kappa$ and $\kappa^{-1}$ map compact sets onto compact sets.
\end{proof}

We also recall the theorems of Weierstrass and Mittag-Leffler, which prescribe the zeros of a holomorphic function and the principal parts of a meromorphic function.

\begin{theorem}[Weierstrass, {\cite[Thm~15.11]{Ru}}]\label{thm:W}
    Let $\Omega \subset \C$ be open, $A \subset \Omega$ a set with no accumulation point in $\Omega$ and $k : A \to \N$. There is $f \in \Hol(\Omega)$ whose zeros are exactly the points $\alpha \in A$, each of order exactly $k(\alpha)$.
\end{theorem}

\begin{theorem}[Mittag-Leffler, {\cite[Thm~13.10]{Ru}}]\label{thm:ML}
    Let $\Omega \subset \C$ be open, $A \subset \Omega$ a set with no accumulation point in $\Omega$, and, for each $\alpha \in A$, let 
    \[ P_\alpha(z) = \sum_{j=1}^{k(\alpha)} \frac{c_{j,\alpha}}{(z-\alpha)^j}. \]
    There is a meromorphic function $H$ on $\Omega$ whose poles are exactly the points of $A$ and such that $H-P_\alpha$ is holomorphic near $\alpha$ for every $\alpha \in A$.
\end{theorem}

Together, these two theorems allow us to interpolate arbitrary values on a discrete set. This will be used in the proof of Theorem~\ref{thm:structure}, to describe the quotient of $\Hol(\D)$ by a space of functions vanishing on a sequence of points.

\begin{corollary}[Interpolation]\label{cor:interp}
    Let $(z_n)_{n \ge 0}$ be pairwise distinct points of $\D$ with no accumulation point in $\D$, and $(c_n)_{n \ge 0}$ be a sequence of complex numbers. There exists $f \in \Hol(\D)$ such that $f(z_n) = c_n$ for all $n \ge 0$.
\end{corollary}

\begin{proof}
    By Theorem~\ref{thm:W}, there is $B \in \Hol(\D)$ with simple zeros exactly at the points $z_n$, so that $B'(z_n) \ne 0$. By Theorem~\ref{thm:ML}, there is a meromorphic function $H$ on $\D$ whose poles are the points $z_n$, all simple, with residue $c_n/B'(z_n)$ at $z_n$. Then $f=BH$ is holomorphic on $\D$ and $f(z_n) = B'(z_n) \operatorname{Res}(H,z_n) = c_n$.
\end{proof}

\subsection{Operator theory} \;

Throughout, $X$ is a Fréchet space, whose topology is defined by an increasing sequence of seminorms $p_0\le p_1\le\cdots$, and $T$ is a continuous linear operator on $X$.
\begin{itemize}
    \item Cyclicity, supercyclicity and hypercyclicity are preserved by similarity.
    \item Cyclicity and supercyclicity are preserved when $T$ is replaced by $cT$, $c \neq 0$.
\end{itemize}

The next two lemmas are the abstract tools behind the obstructions of Section~\ref{sec:obstructions}: the first one gives necessary conditions for supercyclicity, and the second one a simple criterion for non-cyclicity.

\begin{lemma}\label{lem:SC}
    If $T$ is supercyclic on an infinite-dimensional space $X$, then $T$ has dense range and its transpose $T^{*}$ has at most one eigenvalue.
\end{lemma}

\begin{proof}
    Let $x$ be a supercyclic vector and $E = \{\mu T^{n}x : \mu \in \C,\ n \ge 0\}$. The line $\C x$ is closed with empty interior, so $E\setminus\C x$ is still dense. Since it is contained in $T(X)$, the range of $T$ is dense. \medskip

    Suppose that $T^{*} \ell_1 = \lambda_1 \ell_1$ and $T^{*} \ell_2 = \lambda_2 \ell_2$, with $\lambda_1 \neq \lambda_2$ and $\ell_1, \ell_2 \neq 0$. Then $\ell_1, \ell_2$ are linearly independent, so $L = (\ell_1,\ell_2) : X \to \C^2$ is continuous and surjective, and $L(E)$ is dense in $\C^{2}$. We have 
    \[ L(\mu T^{n}x) = \mu\bigl(\lambda_1^{n} \ell_1(x), \lambda_2^{n} \ell_2(x)\bigr). \]

    Up to exchanging the indices, we may assume $\lambda_1 \neq 0$. The set $U = (\C \setminus \{0\}) \times \C$ is open, and the map $q : (s,t) \mapsto t/s$ is continuous from $U$ onto $\C$, so $q(L(E) \cap U)$ form a dense subset of $\C$. Since $L(E)$ is dense, $\ell_1(x) \neq 0$, so
    \[ q(L(E) \cap U) = \left\{ \frac{\lambda_2^n \ell_2(x)}{\lambda_1^n \ell_1(x)} : n \ge 0\right\}. \]
    If $|\lambda_2| = |\lambda_1|$, all the elements of $q(L(E) \cap U)$ have the same modulus. Otherwise, their moduli form a geometric sequence of ratio different from $1$. In neither case are they dense in $\C$, a contradiction.
\end{proof}

Cyclicity is a much weaker property, but it can still be ruled out when the range of $T$ is too small.

\begin{lemma}\label{lem:codim}
    If there are two linearly independent continuous linear functional maps $\ell_1, \ell_2$ on $X$ that vanish on $T(X)$, then $T$ is not cyclic.
\end{lemma}

\begin{proof}
    Let $x\in X$ and $Y = \ker \ell_1 \cap \ker \ell_2$, a closed subspace of codimension $2$. Since $T^n x \in T(X) \subset Y$ for $n \ge 1$, the linear span of the orbit of $x$ is contained in $\C x + Y$. This subspace is closed, as the sum of a closed subspace and a finite-dimensional one, and has codimension at least $1$. Hence it is not dense.
\end{proof}

We now provide cyclic vectors for operators with a total family of eigenvectors.

\begin{lemma}\label{lem:diag}
    Let $(e_n)_{n \ge 0}$ be a sequence in $X$ with dense linear span such that $Te_n = \lambda_ne_n$, where the numbers $\lambda_n$ are pairwise distinct and satisfy $|\lambda_n| \le 1$. Then $T$ is cyclic. More precisely, there are $a_n > 0$ such that the series $f = \sum_{n \ge 0} a_n e_n$ converges and $f$ is a cyclic vector for $T$.
\end{lemma}

\begin{proof}
    For $0 \le N \le n_0$ and $n \ge 0$, let
    \begin{itemize}
        \item $L_{N,n_0}$ be the Lagrange polynomial such that $L_{N,n_0}(\lambda_j)=\delta_{jN}$ for $0\le j\le n_0$,
        \item $\Lambda(n_0)=\max\bigl(1,\max_{N\le n_0}\sup_{|\xi|\le1}|L_{N,n_0}(\xi)|\bigr)$,
        \item $\Lambda^{*}(n)=\max_{k\le n}\Lambda(k)$, so that $\Lambda^{*}$ is non-decreasing and $\Lambda^{*}(n)\ge\Lambda(n)$.
    \end{itemize}
    Set $\Lambda^{*}(-1)=1$ and, recalling that the $p_n$ are the seminorms of $X$,
    \[ a_n = \frac{2^{-n}}{\Lambda^{*}(n-1) \max\bigl(1,p_n(e_n)\bigr)}, 
        \qquad n \ge 0. \]
    For $n \ge k$, $p_k(a_n e_n) \le p_n(a_n e_n) \le 2^{-n}$, so the series $\sum a_n e_n$ converges in $X$. Let $f$ be its sum. Fix $N \le n_0$. By continuity of $L_{N,n_0}(T)$,
    \[ L_{N,n_0}(T)f
        = \sum_{n \ge 0} a_n L_{N,n_0}(\lambda_n) e_n 
        = a_N e_N + \sum_{n > n_0} a_n L_{N,n_0}(\lambda_n) e_n. \]
    If $n > n_0$, then $|L_{N,n_0}(\lambda_n)| \le \Lambda(n_0) \le \Lambda^{*}(n-1)$. Hence, for all $k \le n_0$,
    \[ p_k\bigl(L_{N,n_0}(T)f - a_N e_N \bigr) 
        \le \sum_{n>n_0} \Lambda(n_0) \, a_n \, p_n(e_n)
        \le \sum_{n>n_0} 2^{-n} = 2^{-n_0}. \]
    Letting $n_0\to\infty$, we obtain that $a_Ne_N$, hence $e_N$, lies in the closed linear span of the orbit of $f$, for every $N$. Since the $e_N$ span a dense subspace, $f$ is cyclic.
\end{proof}

\subsection{A factorisation principle}\label{subsec:model} \;

The following proposition contains the common part of the proofs for weights with no zero and weights with one simple zero.

\begin{proposition}\label{prop:model}
    Let $\varphi$ be a holomorphic self-map of $\D$. Let $\kappa \in \Hol(\D)$ be injective, and $\alpha \in \C \setminus \{0\}$, $\beta \in \C$ be such that $\kappa \circ \varphi = \Phi \circ \kappa$, where $\Phi(w)=\alpha w+\beta$. Assume that
    \begin{equation}\label{eq:factorisation}
        m=c \, (\kappa-a)^{\varepsilon} \, \frac{F}{F\circ\varphi}
    \end{equation}
    for some $\varepsilon \in \{0,1\}$, $a \in \C$, $c \in \C \setminus \{0\}$ and some $F \in \Hol(\D)$ without zeros. Then
    \[ \W = M_F \, V \, M_F^{-1}, \qquad
        \text{where} \qquad
        V = c \, M_{(\kappa-a)^{\varepsilon}} \, C_\varphi, \]
    and $V(P \circ \kappa) = c \, (\kappa-a)^{\varepsilon} \,(P \circ \Phi) \circ \kappa$ for every polynomial $P$. Moreover,
    \begin{enumerate}[label=\textup{(\alph*)}]
        \item If $\varepsilon = 1$, then $\one$ is a cyclic vector for $V$, and $F$ is a cyclic vector for $\W$.
        \item If $\varepsilon = 0$, $\beta = 0$, $|\alpha| \le 1$ and $\alpha$ is not a root of unity, then the functions $F \kappa^{n}$, $n \ge 0$, are eigenvectors of $\W$ for the pairwise distinct eigenvalues $c \, \alpha^{n}$, their linear span is dense, and $\W$ is cyclic.
    \end{enumerate}
\end{proposition}

\begin{proof}
For $f \in \Hol(\D)$, by \eqref{eq:factorisation},
\[ M_F^{-1} \W M_F f 
    = \frac{1}{F} \, m \, (F\circ\varphi)(f\circ\varphi)
    = c \, (\kappa-a)^{\varepsilon} (f\circ\varphi) = Vf, \]
and $V(P\circ\kappa)=c\,(\kappa-a)^{\varepsilon}\,(P\circ\kappa\circ\varphi)=c\,(\kappa-a)^{\varepsilon}\,(P\circ\Phi\circ\kappa)$. \medskip

\begin{enumerate}[label=\textup{(\alph*)}]
    \item Define polynomials $Q_n$ by $Q_0 = 1$ and $Q_n(X) = c \, (X-a) \, Q_{n-1}(\Phi(X))$. By induction, for $n \ge 1$, $V^{n} \one = Q_n \circ \kappa$. Since $\Phi$ is affine and invertible, $Q_{n-1} \circ \Phi$ has the same degree as $Q_{n-1}$, so $\deg Q_n = n$. Explicitly,
    \[ Q_n(X)=c^{n}\prod_{j=0}^{n-1}\bigl(\Phi^{[j]}(X)-a\bigr), \]
    whose leading coefficient is $c^{n}\alpha^{n(n-1)/2}\neq0$. The polynomials $Q_0,\dots,Q_N$ have degrees $0,\dots,N$, so they span the space of polynomials of degree at most $N$. Therefore the linear span of $\{V^{n}\one\}_{n\ge0}$ is $\{P\circ\kappa:\ P\text{ polynomial}\}$, which is dense in $\Hol(\D)$ by Lemma~\ref{lem:runge}. Hence $\one$ is cyclic for $V$, and $F=M_F\one$ is cyclic for $\W=M_FVM_F^{-1}$. \medskip

    \item Here $V = c \, C_\varphi$ and $V \kappa^{n} = c \,(\alpha\kappa)^{n} = c \, \alpha^{n} \kappa^{n}$, so $\W(F\kappa^{n}) = c \alpha^{n}F\kappa^{n}$. The numbers $\alpha^{n}$ are pairwise distinct since $\alpha\neq0$ is not a root of unity, and $|\alpha^{n}|\le1$. The span of the $\kappa^{n}$ is dense by Lemma~\ref{lem:runge}, hence so is the span of the $F\kappa^{n}$, since $M_F$ is an isomorphism. Lemma~\ref{lem:diag}, applied to $c^{-1}\W$, shows that $\W$ is cyclic. \qedhere
\end{enumerate}
\end{proof}

It remains to explain how a factorisation of the form \eqref{eq:factorisation} can be found. The next remark reduces this question to a linear functional equation.

\begin{remark}\label{rem:cohom}
    Let $\kappa$, $\Phi$ be as in Proposition~\ref{prop:model}. Suppose that $m$ has no zero ($\varepsilon=0$), or has exactly one zero $z_0$, simple, with $a=\kappa(z_0)$ ($\varepsilon=1$). Since $\kappa$ is injective, $\kappa-a$ has a simple zero at $z_0$ and no other zero, so $\eta = m/(\kappa-a)^{\varepsilon}$ is holomorphic and zero-free. Writing $\eta = c \, e^{g}$ with $g \in \Hol(\D)$, which is possible since $\D$ is simply connected \cite[Thm~13.11]{Ru}, the factorisation \eqref{eq:factorisation} holds with $F = e^{v}$ as soon as $v \in \Hol(\D)$ solves the \emph{functional equation}
    \begin{equation}\label{eq:cohom}
        v - (v\circ\varphi) = g.
    \end{equation}
    Conversely, if \eqref{eq:factorisation} holds with $F = e^{v}$, then $v - (v\circ\varphi) - g$ is a continuous function with values in $2i\pi\Z$, hence constant. Solving \eqref{eq:cohom} is thus the only remaining issue. Its solvability depends on the class of $\varphi$. We solve it for elliptic symbols that are not automorphisms in Lemma~\ref{lem:cohom-ell}, for non-elliptic symbols in Corollary~\ref{cor:cohom-nonell}, and for the rotations of class (iii) in Lemma~\ref{lem:cohom-rot}. For elliptic automorphisms of finite order, the factorisation principle does not give cyclicity, since $\Phi(w) = e^{i\theta}w$ with $e^{i\theta}$ a root of unity, and we use a different model in Section~\ref{sec:rotations}.
\end{remark}

\section{Reductions and obstructions}\label{sec:obstructions}

In this section, we justify the reductions announced in Subsection~\ref{subsec:reductions}. We first normalise the symbol and the weight by similarities. We then show that cyclicity fails when $\varphi$ is not injective or when $m$ has two zeros, and that supercyclicity fails in most of the remaining cases.

\subsection{Similarities} \;

Two kinds of similarities will be used repeatedly: conjugation by a composition operator, which acts on the symbol, and conjugation by a multiplication operator, which acts on the weight. \medskip

If $\psi$ is an automorphism of $\D$, a direct computation gives
\begin{equation}\label{eq:conj-aut}
    C_\psi \, W_{m,\varphi} \, C_\psi^{-1} 
    = W_{m \circ \psi, \, \psi^{-1} \circ \varphi \circ \psi}.
\end{equation}
The symbol $\psi^{-1} \circ \varphi \circ \psi$ belongs to the same class as $\varphi$, and $m \circ \psi$ has as many zeros as $m$, with the same multiplicities. If $\varphi$ is elliptic with fixed point $a$, choosing $\psi$ with $\psi(0) = a$, we may therefore assume that $\varphi(0) = 0$. If moreover $\varphi$ is an automorphism, it then becomes a rotation $R_\theta$. \medskip

If $h \in \Hol(\D)$ has no zero, then
\begin{equation}\label{eq:conj-mult}
    M_h^{-1} \, W_{m,\varphi} \, M_h
        = W_{m (h \circ \varphi)/h, \, \varphi}.
\end{equation}
This similarity is the heart of the factorisation principle of Subsection~\ref{subsec:model}.

\subsection{Obstructions to cyclicity} \;

The following proposition shows that the restrictions made in the introduction are necessary for cyclicity: a second zero of $m$, or a failure of injectivity of $\varphi$, makes the range of $\W$ too small.

\begin{proposition}\label{prop:noncyclic}
    If $m$ has at least two zeros in $\D$ counted with multiplicity, or if $\varphi$ is not injective, then $\W$ is not cyclic.
\end{proposition}

\begin{proof}
By Lemma~\ref{lem:codim}, it is enough to find two linearly independent continuous linear functional maps vanishing on the range of $\W$. \medskip

If $m$ vanishes at two distinct points $z_1,z_2$, every function $\W f$ vanishes at $z_1$ and $z_2$, and we take $\ell_i=\delta_{z_i}$, the evaluation at $z_i$. If $m$ has a zero of order at least two at $z_1$, every function $\W f$ has a zero of order at least two at $z_1$, and we take $\ell_1=\delta_{z_1}$ and $\ell_2:f\mapsto f'(z_1)$. \medskip

Suppose that $\varphi(z_1) = \varphi(z_2)$ with $z_1 \neq z_2$. For two points $u,v \in \D$ with $\varphi(u) = \varphi(v)$, the functional $\ell_{u,v} = m(v) \, \delta_u - m(u) \, \delta_v$ vanishes on the range of $\W$, since
\[  \ell_{u,v}(\W f)
    = m(u) m(v) \bigl(f(\varphi(u)) - f(\varphi(v))\bigr) = 0. \]
    
Let $U_1, U_2$ be disjoint open discs centred at $z_1, z_2$. Since $\varphi$ is not constant, the set $V = \varphi(U_1) \cap \varphi(U_2)$ is an open neighbourhood of $\varphi(z_1)$ by the open mapping theorem. The zeros of $m$ form a countable set, so we can choose two distinct points $w, w'\in V$ which are not images under $\varphi$ of zeros of $m$. Pick $u, u' \in U_1$ and $v, v' \in U_2$ with $\varphi(u) = \varphi(v) = w$ and $\varphi(u') = \varphi(v') = w'$. The four points $u,v,u',v'$ are pairwise distinct and $m$ does not vanish at them. Point evaluations at distinct points are linearly independent, so $\ell_{u,v}$ and $\ell_{u',v'}$ are linearly independent.
\end{proof}

\subsection{Obstructions to supercyclicity} \;

Supercyclicity is a much more demanding property. By Lemma~\ref{lem:SC}, it is ruled out as soon as the range of $\W$ is not dense, or as soon as the transpose $\W^{*}$ has two distinct eigenvalues. The next proposition shows that one of these two situations occurs whenever $m$ has a zero or $\varphi$ has a fixed point.

\begin{proposition}\label{prop:nonSC}
    Let $m \not \equiv 0$.
    \begin{enumerate}[label=\textup{(\alph*)}]
        \item If $m$ has a zero in $\D$, then $\W$ is not supercyclic (hence, not hypercyclic).
        \item If $\varphi$ has a fixed point in $\D$ (including $\varphi = \mathrm{id}$), then $\W$ is not supercyclic.
    \end{enumerate}
\end{proposition}

\begin{proof} \;
\begin{enumerate}[label=\textup{(\alph*)}]
    \item If $m(z_0) = 0$, the range of $\W$ is contained in the closed hyperplane $\ker \delta_{z_0}$, so it is not dense, and $\W$ is not supercyclic by Lemma~\ref{lem:SC}. \medskip

    \item Let $a$ be the fixed point. If $m(a) = 0$, we conclude by (a). Assume $m(a) \neq 0$. By \eqref{eq:conj-aut}, we may assume $a = 0$. Let $\lambda = \varphi'(0)$. If $\varphi \neq \mathrm{id}$, the Schwarz lemma gives $\lambda \neq 1$. We have
    \[ \; \qquad (\W f)(0) = m(0) f(0), \qquad
        (\W f)'(0) = m'(0) f(0) + m(0) \lambda f'(0). \]
    Hence $\W^{*} \delta_0 = m(0) \, \delta_0$, and, with $\alpha=m'(0)/(m(0)(\lambda-1))$, the functional $\ell : f \mapsto  f'(0) + \alpha f(0)$ satisfies $\W^{*} \ell = m(0) \lambda \, \ell$. Since $m(0) \neq m(0)\lambda$, the transpose $\W^{*}$ has two distinct eigenvalues and $\W$ is not supercyclic by Lemma~\ref{lem:SC}. \medskip
    
    If $\varphi=\mathrm{id}$, then $\W=M_m$ and $M_m^{*}\delta_z=m(z)\delta_z$ for every $z\in\D$. If $m$ is not constant, $M_m^{*}$ has at least two eigenvalues. If $m$ is constant, $M_m$ is a multiple of the identity, whose orbits are contained in lines. \qedhere
\end{enumerate}
\end{proof}

In view of Propositions~\ref{prop:noncyclic} and~\ref{prop:nonSC}, \emph{we assume from now on that $\varphi$ is injective and that $m$ has either no zero in $\D$, or exactly one zero, which is simple.} Supercyclicity can only occur for a zero-free weight and a non-elliptic symbol; in all other cases, cyclicity is the only property left to study.

\section{Elliptic symbols that are not automorphisms}\label{sec:elliptic-nonaut}

In this section, $\varphi$ is injective, elliptic and not an automorphism. By \eqref{eq:conj-aut}, we assume that $\varphi(0) = 0$. Then $\lambda = \varphi'(0)$ satisfies $0 < |\lambda| < 1$, using the injectivity of $\varphi$ and the Schwarz lemma. Let $K$ be the Koenigs function of $\varphi$ (Theorem~\ref{thm:koenigs}). It is injective and $K \circ \varphi = \lambda K$. Since the iterates of $\varphi$ converge geometrically to $0$ (Lemma~\ref{lem:schwarz}), the functional equation \eqref{eq:cohom} can be solved by an explicit series.

\begin{lemma}\label{lem:cohom-ell}
    Let $g \in \Hol(\D)$ with $g(0) = 0$. The series $\sum (g \circ \iter{n})$ converges uniformly on compact subsets of $\D$, and its sum $v \in \Hol(\D)$ satisfies $v - (v \circ \varphi) = g$.
\end{lemma}

\begin{proof}
    Let $r \in (0,1)$, and let $\delta \in (0,1)$ be given by Lemma~\ref{lem:schwarz}. Since $g(0) = 0$, there exists $C > 0$ such that $|g(w)| \le C|w|$ for $|w| \le r$. For $|z| \le r$, $|\iter{n}(z)| \le \delta^{n}|z| \le \delta^n r$, hence
    \[ \bigl|g(\iter{n}(z))\bigr|
        \le C \, |\iter{n}(z)| \le C \, r \, \delta^{n}. \]
    The series therefore converges normally on $\overline{D}(0,r)$, and $v \in \Hol(\D)$. Finally,
    \[ v - (v \circ \varphi) = \sum_{n \ge 0} (g \circ \iter{n}) - \sum_{n \ge 1} (g \circ \iter{n}) = g. \qedhere \]
\end{proof}

With Lemma~\ref{lem:cohom-ell} at hand, the factorisation principle of Subsection~\ref{subsec:model} applies with the Koenigs function as linearising coordinate, and we obtain the main result of this section.

\begin{theorem}\label{thm:elliptic-nonaut}
    Let $\varphi$ be an injective elliptic self-map of $\D$ which is not an automorphism, and let $m$ have either no zero or exactly one zero, which is simple. Then $\W$ is cyclic and not supercyclic.
\end{theorem}

\begin{proof}
    We have already reduced to $\varphi(0) = 0$. Let $\varepsilon \in \{0,1\}$ be the number of zeros of $m$, let $a = K(z_0)$ if $m$ vanishes at $z_0$, and $a = 0$ otherwise. As in Remark~\ref{rem:cohom}, $\eta = m/(K-a)^{\varepsilon}$ is holomorphic and zero-free. Let $c = \eta(0)$ and write $\eta = c \, e^{g}$ with $g(0) = 0$. Lemma~\ref{lem:cohom-ell} provides $v \in \Hol(\D)$ with $v - (v \circ \varphi) = g$. With $F = e^{v}$, we obtain
    \[ m = c \, (K-a)^{\varepsilon} \, e^{v-(v \circ \varphi)}
        = c \, (K-a)^{\varepsilon} \, \frac{F}{F\circ\varphi}. \]
        
    We apply Proposition~\ref{prop:model} with $\kappa=K$ and $\Phi(w)=\lambda w$. If $\varepsilon=1$, part (a) shows that $F$ is cyclic. If $\varepsilon=0$, part (b) applies, since $0<|\lambda|<1$, and $\W$ is cyclic. By Proposition~\ref{prop:nonSC}(b), $\W$ is not supercyclic.
\end{proof}

\begin{remark}\label{rem:ell-zero-free}
    When $m$ has no zero, the proof gives a precise description of the dynamics. Here $F = e^{v} = \prod_{n \ge 0} (\frac{\eta}{c} \circ \iter{n})$ and $\W = c \, M_F C_\varphi M_F^{-1}$.
    \begin{enumerate}[label=\textup{(\alph*)}]
        \item The functions $FK^{n}$, $n \ge 0$, form a total family of eigenvectors of $\W$, for the pairwise distinct eigenvalues $c\lambda^{n}$. \medskip
        \item Since $\iter{n} \to 0$ uniformly on compact subsets of $\D$, for every $f \in \Hol(\D)$,
        \[ c^{-n} \, \W^{\,n} f
            = F \cdot \Bigl(\frac{f}{F} \circ \iter{n}\Bigr)
            \longrightarrow \frac{f(0)}{F(0)} \, F 
            \quad \text{ in }\Hol(\D). \]
        The normalised iterates of $\W$ converge pointwise to a projection of rank one.
    \end{enumerate}
    When $m$ has one simple zero, the proof shows that $\W^{\,n} F = Q_n(K) \, F$, where $Q_n(X) = c^{n} \prod_{j=0}^{n-1} (\lambda^{j}X - a)$ is a polynomial of degree $n$.
\end{remark}

\section{Non-elliptic symbols}\label{sec:nonelliptic}

In this section, $\varphi$ is injective and has no fixed point in $\D$. We denote by $\sigma$ an injective solution of the Abel equation $\sigma\circ\varphi=\sigma+1$ (Theorem~\ref{thm:abel}).

\subsection{The functional equation $\boldsymbol{v - (v \circ \varphi) = g}$} \;

The following lemma is the key point of this section. It is stated for an arbitrary domain $\Omega\subset\C$ such that $\Omega+1\subset\Omega$.

\begin{lemma}\label{lem:difference}
Let $\Omega\subset\C$ be a domain with $\Omega+1\subset\Omega$. For every $b\in\Hol(\Omega)$, there is $\gamma\in\Hol(\Omega)$ such that for all $w \in \Omega$,
\[ \gamma(w+1) - \gamma(w) = b(w). \]
\end{lemma}

\begin{proof}
    We divide the proof in three parts. \medskip
    
    \emph{Step 1: the quotient surface.} Let $\Omega_\infty=\bigcup_{n\ge0}(\Omega-n)$. Since $\Omega\subset\Omega-1$, this is an increasing union of domains, so $\Omega_\infty$ is a domain, and $\Omega_\infty+1=\Omega_\infty$. The group $\Z$ acts on $\C$ by the translations $w\mapsto w+k$. This action is free and properly discontinuous, since a non-trivial translation moves every point by at least $1$. \medskip

    Hence, $\C/\Z$ is a Riemann surface, and the projection $\pi : \C \to \C/\Z$ is a holomorphic covering map. Denote by $S = \Omega_\infty/\Z = \pi(\Omega_\infty)$. If $S$ were compact in $\C/\Z$, since $\pi$ is an open map, $S$ would also be open in $\C/\Z$. Using the connexity of $\C/\Z$, we would have $S = \C/\Z \simeq \C\setminus\{0\}$, which is not compact, and that is a contradiction. \medskip
    
    Note that every point of $S$ has the form $\pi(w)$ with $w \in \Omega$, since $w-n \in \Omega_\infty$ with $w \in \Omega$ implies $\pi(w-n) = \pi(w)$. \medskip

    \emph{Step 2: a smooth solution.} Let $(V_i)_{i \in I}$ be a locally finite cover of $S$ by open sets such that, for each $i \in I$, $\pi^{-1}(V_i) = \bigcup_{k \in \Z} (W_i + k)$, with $W_i \subset \Omega$ mapped homeomorphically onto $V_i$ by $\pi$. Note that the union is disjoint. Such a cover exists by the last assertion of Step~1, since $\Omega$ is open and $S$ is second countable. Let $(\rho_i)$ be a smooth partition of unity on $S$ with $\operatorname{supp}\rho_i \subset V_i$. For $w \in \Omega \cap \pi^{-1}(V_i)$, let $k_i(w) \in \Z$ be the integer such that $w \in W_i+k_i(w)$, and let $b_i(w) = w-k_i(w) \in W_i \subset \Omega$. Set
    \[ S_i(w) = \begin{cases}
        \sum_{j=0}^{k_i(w)-1} b(w)(b_i(w)+j) & \text{if } k_i(w) \ge 0, \\
        -\sum_{j=k_i(w)}^{-1} b(w)(b_i(w)+j) & \text{if } k_i(w) < 0.
    \end{cases} \]
    
    In the second case, $b_i(w)+j = w+(j-k_i(w))$ with $j-k_i(w) \ge 0$, so $b_i(w)+j \in \Omega$ since $w \in \Omega$ and $\Omega+1 \subset \Omega$. In the first case, $b_i(w)+j \in \Omega$ because $b_i(w) \in \Omega$. Since $k_i$ is locally constant, $S_i$ is holomorphic on $\Omega \cap \pi^{-1}(V_i)$, and a direct check in both cases gives $S_i(w+1) - S_i(w) = b(w)$ whenever $w \in \Omega \cap \pi^{-1}(V_i)$. Define
    \[ \gamma_0(w) 
        = \sum_{i\in I} \rho_i(\pi(w)) \, S_i(w) \qquad (w\in\Omega), \]
    where each term is extended by $0$ outside $\pi^{-1}(V_i)$. Each term is smooth on $\Omega$, because $\operatorname{supp}\rho_i$ is a closed subset of $S$ contained in $V_i$, and the sum is locally finite. Since $\pi(w+1) = \pi(w)$ and $\sum_i \rho_i = 1$, we get $\gamma_0(w+1) -\gamma_0(w) = b(w)$ for all $w \in \Omega$. \medskip

    \emph{Step 3: correction by a $\bar\partial$-problem on $S$.} Let $\omega_0 = \bar\partial \gamma_0$, a smooth $(0,1)$-form on $\Omega$. Since $b$ is holomorphic, $\omega_0$ is invariant under $w \mapsto w+1$ on $\Omega$. By induction, its values at $w$ and $w+k$ coincide for $w \in \Omega$, $k \ge 0$. Hence, denoting by $\pi^*$ the pullback map associated with $\pi$, there is a smooth $(0,1)$-form $\omega$ on $S$ such that $\pi^{*}\omega = \omega_0$ on $\Omega$. On $V_i$, $\omega$ is the push-forward of $\omega_0$ by $\pi|_{W_i}$, and this does not depend on the choice of the translate of $W_i$ contained in $\Omega$. Since $S$ is a non-compact Riemann surface, the equation $\bar\partial u = \omega$ has a smooth solution $u$ on $S$ (see \cite[\S\S15 and 25--26]{Fo}). Then $\gamma = \gamma_0 - (u \circ \pi)$ satisfies $\bar\partial \gamma = \omega_0 - \pi^{*}\omega = 0$ on $\Omega$, so $\gamma \in \Hol(\Omega)$, and $\gamma(w+1) - \gamma(w) = b(w)$, since $u \circ \pi$ is $1$-periodic.
\end{proof}

Transported to the disc by the Abel function of Theorem~\ref{thm:abel}, Lemma~\ref{lem:difference} solves the functional equation \eqref{eq:cohom} for every injective non-elliptic symbol.

\begin{corollary}\label{cor:cohom-nonell}
    Let $\varphi$ be an injective holomorphic self-map of $\D$ without fixed point in $\D$. Then $C_\varphi-I$ is surjective on $\Hol(\D)$. Equivalently, for every $g \in \Hol(\D)$, there is $v \in \Hol(\D)$ with $v - (v \circ \varphi) = g$.
\end{corollary}

\begin{proof}
    Let $\sigma$ be as in Theorem~\ref{thm:abel} and $\Omega = \sigma(\D)$, so that $\Omega+1 \subset \Omega$. Given $k \in \Hol(\D)$, apply Lemma~\ref{lem:difference} to $b = k \circ \sigma^{-1}$, and let $G = \gamma \circ \sigma$. Then
    \[ G \circ \varphi = \gamma \circ (\sigma+1) 
        = (\gamma \circ \sigma) + (b \circ \sigma) = G+k. \]
    Taking $k=-g$ and $v=G$ gives the second formulation.
\end{proof}

\subsection{Cyclicity and hypercyclicity} \;

For completeness, we recall the proof of the theorem of Grosse-Erdmann and Mortini in the form we need.

\begin{proposition}[{\cite[Thm~3.21]{GM}}]\label{prop:GM}
    If $\varphi$ is injective and has no fixed point in $\D$, then $C_\varphi$ is hypercyclic on $\Hol(\D)$.
\end{proposition}

\begin{proof}
    Since $\Hol(\D)$ is a separable Fréchet space, by Birkhoff's transitivity theorem \cite[Thm~2.19]{GP} it suffices to show that, for $f_0, f_1 \in \Hol(\D)$, $r \in (0,1)$ and $\epsilon > 0$, there are $n \ge 0$ and $P \in \Hol(\D)$ with $|P-f_0| < \epsilon$ and $|(P \circ \iter{n}) - f_1| < \epsilon$ on $K = \overline{D}(0,r)$. \medskip
    
    Let $\omega \in \partial\D$ be the Denjoy--Wolff point of $\varphi$ (Theorem~\ref{thm:DW}). Choose $\delta > 0$ such that the closed disc $\Delta = \overline{D}(\omega,\delta)$ does not meet $K$, and then $n$ such that $L=\iter{n}(K)\subset\Delta$. \medskip

    The map $\iter{n}$ is injective and holomorphic on $\D$, and the curve $J = \iter{n}(\partial K)$ is a Jordan curve. The set $\iter{n}(\operatorname{int}K)$ is open by the open mapping theorem, connected, bounded and disjoint from $J$, so it is contained in the interior domain $\operatorname{int}(J)$ of $J$. It is also closed in $\operatorname{int}(J)$: if $\iter{n}(z_k) \to y \in \operatorname{int}(J)$ with $z_k \in \operatorname{int}K$, a subsequence of $(z_k)$ converges to some $z \in K$, $y = \iter{n}(z)$, and $z \notin \partial K$ since $y \notin J$. Hence $\iter{n}(\operatorname{int}K) = \operatorname{int}(J)$, $L = \operatorname{int}(J) \cup J$, and $\C\setminus L$ is the exterior domain of $J$, which is connected. \medskip

    Let $z\notin K\cup L$. We join $z$ to $\infty$ in $\C \setminus (K \cup L)$. If $z \notin \Delta$, this is possible in $\C \setminus (K \cup \Delta)$, since the complement of two disjoint closed discs is connected. If $z \in \Delta$, let 
    \begin{itemize}
        \item $\gamma : [0,1] \to \C \setminus L$ be a path from $z$ to a point outside $\Delta$,
        \item $t_* = \inf\{t : \gamma(t) \notin \Delta\}$ and $d = \operatorname{dist}(\Delta,K) > 0$.
    \end{itemize}
    Choose $t_1 > t_*$ such that $\gamma(t_1) \notin \Delta$ and $\gamma([t_*,t_1]) \subset D(\gamma(t_*),d/2)$. Then $\gamma([0,t_1])$ avoids $L$, and also $K$, since $\gamma([0,t_*]) \subset \Delta$. We conclude using $\gamma(t_1) \notin \Delta$. \medskip

    Let $h$ be a map satisfying
    \begin{itemize}
        \item $h = f_0$ on a neighbourhood of $K$,
        \item $h = f_1 \circ (\iter{n})^{-1}$ on a neighbourhood of $L$ contained in $\iter{n}(\D)$,
    \end{itemize}
    the neighbourhoods being chosen disjoint. Then $h$ is holomorphic on a neighbourhood of $K \cup L$. By Runge's theorem \cite[Thm~13.9]{Ru}, there is a polynomial $P$ with $|P - f_0| < \epsilon$ on $K$ and
    \[ |P - (f_1\circ(\iter{n})^{-1})| < \epsilon \text{ on } L
        \implies |P\circ\iter{n}-f_1|<\epsilon \text{ on } K. \qedhere \]
\end{proof}

We can now combine Corollary~\ref{cor:cohom-nonell} with the factorisation principle. For a zero-free weight, $\W$ becomes similar to $C_\varphi$. For a weight with one simple zero, it becomes similar to the product of $C_\varphi$ with the multiplication by $\sigma-\sigma(z_0)$, to which Proposition~\ref{prop:model}(a) applies.

\begin{theorem}\label{thm:nonelliptic}
    Let $\varphi$ be an injective holomorphic, non-elliptic self-map of $\D$.
    \begin{enumerate}[label=\textup{(\alph*)}]
        \item If $m$ has no zero, there is a zero-free $F \in \Hol(\D)$ with $\W = M_F C_\varphi M_F^{-1}$. \\ In particular, $\W$ is hypercyclic.
        \item If $m$ has exactly one zero $z_0$, which is simple, there is a zero-free $F \in \Hol(\D)$ with $\W = M_F \, M_{\sigma-\sigma(z_0)} C_\varphi \, M_F^{-1}$. The function $F$ is a cyclic vector for $\W$, and $\W$ is not supercyclic.
    \end{enumerate}
\end{theorem}

\begin{proof}
    Let $\varepsilon \in \{0,1\}$ be the number of zeros of $m$, $a = \sigma(z_0)$ if $\varepsilon = 1$ and $a = 0$ otherwise. By Remark~\ref{rem:cohom}, $\eta = m/(\sigma-a)^{\varepsilon}$ is zero-free. Hence, we may write $\eta = e^{g}$. By Corollary~\ref{cor:cohom-nonell}, there is $v \in \Hol(\D)$ with $v - (v \circ \varphi) = g$, and $F = e^{v}$ satisfies $m = (\sigma-a)^{\varepsilon}F/(F\circ\varphi)$. Proposition~\ref{prop:model}, with $\kappa = \sigma$, $\Phi(w) = w+1$ and $c = 1$, gives $\W = M_F \, M_{(\sigma-a)^{\varepsilon}} C_\varphi \, M_F^{-1}$.
    \begin{enumerate}[label=\textup{(\alph*)}]
        \item Here $\W$ is similar to $C_\varphi$, which is hypercyclic by Proposition~\ref{prop:GM}.
        \item By Proposition~\ref{prop:model}(a), $F$ is cyclic for $\W$. \\
        By Proposition~\ref{prop:nonSC}(a), $\W$ is not supercyclic. \qedhere
    \end{enumerate}
\end{proof}

\begin{remark}
Part (a) shows much more than hypercyclicity: every dynamical property of $C_\varphi$ preserved by similarity (mixing, chaos, frequent hypercyclicity, \dots) is shared by $\W$. Hypercyclicity alone can also be obtained directly, without Corollary~\ref{cor:cohom-nonell}: with the notation \eqref{eq:iterates}, $m_n$ has no zero, and the proof of Proposition~\ref{prop:GM} applies to $\W$ if one approximates $(f_1/m_n)\circ(\iter{n})^{-1}$ on $L$ within $\varepsilon/\sup_K|m_n|$.
\end{remark}

\subsection{Structure of the dynamics for a weight with one zero} \;

When $m$ has a zero, $\W$ is cyclic but not supercyclic, by Theorem~\ref{thm:nonelliptic}(b). We now show that the zero of $m$ is the only obstruction to hypercyclicity, in the following sense: $\W$ is hypercyclic on a closed invariant subspace determined by the backward orbit of the zero, and it acts on the corresponding quotient as a weighted shift. \medskip

Let $m$ have exactly one zero $z_0$, which is simple. Define the backward orbit of $z_0$ by $z_{n+1} = \varphi^{-1}(z_n)$ as long as $z_n \in \varphi(\D)$; the sequence stops if some $z_k \notin \varphi(\D)$, which can only happen if $\varphi$ is not an automorphism. Let $Z = \{z_0, z_1, \dots\}$, a finite or infinite set.

\begin{lemma}\label{lem:Z}
    The $z_n$ are pairwise distinct, and $Z$ has no accumulation point in $\D$.
\end{lemma}

\begin{proof}
    If $z_n = z_p$ with $n < p$, then $\varphi^{[p-n]}(z_n) = z_n$, so $\varphi^{[p-n]}$ has a fixed point in $\D$. This contradicts Theorem~\ref{thm:DW}, since the iterates of $\varphi^{[p-n]}$ converge to a point of $\partial\D$. If infinitely many $z_n$ belonged to a compact set $L \subset \D$, we would have $\iter{n}(z_n) = z_0$ for infinitely many $n$, whereas $\iter{n}$ converges uniformly on $L$ to a point of $\partial\D$.
\end{proof}

Let $X_Z = \{f \in \Hol(\D) : \forall z \in Z, \; f(z)=0\}$, a closed $\W$-invariant subspace.

\begin{theorem}\label{thm:structure}
    Let $\varphi$ be injective without fixed point in $\D$, and let $m$ have exactly one zero $z_0$, which is simple.
    \begin{enumerate}[label=\textup{(\alph*)}]
        \item $X_Z = \bigcap_{n \ge 0} \overline{\W^{\,n}(\Hol(\D))}$.
        \item The restriction $\W|_{X_Z}$ is hypercyclic.
        \item The map $f \mapsto (f(z_n))_n$ induces an isomorphism from $\Hol(\D)/X_Z$ onto $\C^{k+1}$ if $Z = \{z_0,\dots,z_k\}$, and onto $\C^{\N}$ with the product topology if $Z$ is infinite. The operator induced by $\W$ is the weighted forward shift
        \[ (c_0, c_1, c_2, \dots)
            \longmapsto \bigl(0, \ m(z_1)c_0, \ m(z_2)c_1, \dots\bigr), \]
        whose weights do not vanish. It is cyclic, and nilpotent if $Z$ is finite.
    \end{enumerate}
\end{theorem}

\begin{proof} \;
    \begin{enumerate}[label=\textup{(\alph*)}]
        \item By \eqref{eq:iterates},
        \[ \; \qquad \W^{\,n}(\Hol(\D)) = m_n \, C_\varphi^n(\Hol(\D)), \qquad m_n = \prod_{k<n} (m \circ \iter{k}). \]
        The set of the zeros of $m_n$ is $\{z \in \D : \exists k < n, \; \iter{k}(z) = z_0\} = \{z_k : k < n\}$. All the zeros are simple, since $\varphi$ is injective. Moreover, since $\iter{n}$ is injective, $C_\varphi^n(\Hol(\D))$ is dense in $\Hol(\D)$ using Lemma~\ref{lem:runge}. As $M_{m_n}$ is continuous and $m_n\Hol(\D)$ is closed (it is the set of functions vanishing at the zeros of $m_n$),
        \[ \; \qquad \overline{\W^{\,n}(\Hol(\D))}
            = m_n \Hol(\D)
            = \{f \in \Hol(\D) : \forall k < n, \; f(z_k)=0\}. \]
        Taking the intersection over $n$ gives $X_Z$. \medskip

        \item By Theorem~\ref{thm:W} and Lemma~\ref{lem:Z}, there is $B\in\Hol(\D)$ whose zeros are exactly the points of $Z$, all simple; $B$ is a polynomial if $Z$ is finite. Then $X_Z = B \Hol(\D)$ and $M_B : \Hol(\D) \to X_Z$ is an isomorphism. In addition,
        \[ (B \circ \varphi)(z) = 0 \iff \varphi(z) \in Z \iff z \in Z \setminus \{z_0\}. \]
        All the zeros are simple because $\varphi$ is injective. Note that $\varphi(z_0) \notin Z$, otherwise we would have $z_0 = z_{n+1}$ for some $n$, contradicting Lemma~\ref{lem:Z}. Hence $m \, (B \circ \varphi)$ has simple zeros exactly at the points of $Z$, and $m \, (B \circ \varphi) = B \, \widetilde m$ with $\widetilde m \in \Hol(\D)$ zero-free. Then
        \[ \; \qquad \W(Bg) = m \, (B \circ \varphi) \, (g \circ \varphi)
            = B \cdot W_{\widetilde m,\varphi} \, g, \]
        that is, $\W|_{X_Z}=M_B\,W_{\widetilde m,\varphi}\,M_B^{-1}$. Since $W_{\widetilde m,\varphi}$ is hypercyclic by Theorem~\ref{thm:nonelliptic}(a), we obtain the result. \medskip

        \item The map $f \mapsto (f(z_n))_n$ is continuous and linear, its kernel is $X_Z$, and it is surjective by Corollary~\ref{cor:interp}. By the open mapping theorem, it induces an isomorphism of $\Hol(\D)/X_Z$ onto $\C^{Z}$. Let $n \ge 1$. Then
        \[ \; \qquad (\W f)(z_0) = 0, \quad 
            (\W f)(z_n) = m(z_n) f(\varphi(z_n)) = m(z_n) f(z_{n-1}). \]
        Hence, the induced operator is the weighted shift above, and $m(z_n) \neq 0$ for $n \ge 1$ since $z_n \neq z_0$. The span of the orbit of $(1,0,0,\dots)$ is the space of finitely supported sequences, which is dense. \qedhere
    \end{enumerate}
\end{proof}

\begin{remark}
    $\W$ is an extension of a hypercyclic operator by a cyclic weighted shift.
    \begin{itemize}
        \item If $\varphi$ is an automorphism, $Z$ is infinite and $X_Z$ has infinite codimension.
        \item If $\varphi$ is not an automorphism, $X_Z$ has finite codimension if and only if the backward orbit of $z_0$ leaves $\varphi(\D)$.
    \end{itemize}
    The same construction applies when $\varphi$ is elliptic, not an automorphism, and $z_0$ is not the fixed point of $\varphi$: the proof of Lemma~\ref{lem:Z} still applies (the only periodic point of $\varphi$ in $\D$ is its fixed point, and $\iter{n}$ converges to the fixed point), and $\W|_{X_Z}$ is similar to an operator with zero-free weight, which is cyclic but not supercyclic by Theorem~\ref{thm:elliptic-nonaut}.
\end{remark}

\section{Elliptic automorphisms of finite order}\label{sec:rotations}

Let $\varphi$ be an elliptic automorphism of finite order, that is, an elliptic automorphism conjugate to a rotation $R_\theta$ with $\theta/2\pi\in\Q$. By \eqref{eq:conj-aut}, we assume from now on that $\varphi=R_\theta$, and we write $\zeta=e^{i\theta}$. By Proposition~\ref{prop:nonSC}(b), $\W$ is never supercyclic, and only cyclicity has to be studied.

\subsection{The matrix model for zero-free weights} \;

Let $\theta/2\pi = p/q$ with $\gcd(p,q) = 1$, $q \ge 1$; then $\zeta$ is a primitive $q$-th root of unity. The case $q=1$ is $\varphi=\mathrm{id}$. Let
\[ \mu(z) = \prod_{k=0}^{q-1} m(\zeta^{k}z). \]
Since $\mu(\zeta z) = \mu(z)$, only the Taylor coefficients of $\mu$ of index divisible by $q$ are non-zero, and there is $\nu \in \Hol(\D)$ with $\mu(z) = \nu(z^{q})$. Note that $\W^{\,q} = M_\mu$.

\begin{lemma}[matrix model]\label{lem:matrix}
    Every map $f \in \Hol(\D)$ can be written uniquely as $f(z) = \sum_{s=0}^{q-1} z^{s} F_s(z^{q})$ with $F_s \in \Hol(\D)$, and $f \in \Hol(\D) \mapsto (F_0, \dots, F_{q-1}) \in \Hol(\D)^{q}$ is a topological isomorphism. Under this isomorphism, $\W$ becomes the multiplication operator $M_A : F \mapsto AF$ by a matrix $A \in \mathcal M_q(\Hol(\D))$, and, for every $u \in \D$,
    \[ A(u)^{q} = \nu(u) \, I_q, \qquad \chi_{A(u)}(X) = X^{q}-\nu(u). \]
\end{lemma}

\begin{proof}
    Grouping the Taylor coefficients of $f$ according to their index modulo $q$ gives the decomposition. We write
    \[ f(z) = \sum_{n \ge 0} a_n z^n = \sum_{s=0}^{q-1} \left(\sum_{j \ge 0} a_{jq+s} z^{jq+s}\right) = \sum_{s=0}^{q-1} z^s \left(\sum_{j \ge 0} a_{jq+s} (z^q)^j \right). \]
    Since the series $\sum a_{jq+s} w^j$ has the same radius of convergence as that of $\sum a_n z^n$, $F_s \in \Hol(\D)$. Let $j \in \{0, \dots, q-1\}$. Then $(\zeta^j z)^q = z^q$, so
    \[ f(z) = \sum_{s=0}^{q-1} z^s F_s(z^q) = 0 \implies
        f(\zeta^j z) = \sum_{s=0}^{q-1} \zeta^{js} z^s F_s(z^q) = 0.  \]
    We fix $r \in \{0, \dots, q-1\}$. Dividing by $\zeta^{jr}$ and summing over $j$,
    \[ 0 = \sum_{j=0}^{q-1} \zeta^{-jr} f(\zeta^j z) = \sum_{j=0}^{q-1} \sum_{s=0}^{q-1} \zeta^{j(s-r)} z^s F_s(z^q) = \sum_{s=0}^{q-1} \left(\sum_{j=0}^{q-1} \zeta^{j(s-r)}\right) z^s F_s(z^q) = qz^r F_r(z^q), \]
    since $\sum_{j=0}^{q-1} \zeta^{j(s-r)} = 0$ if $s \neq r$, and $\sum_{j=0}^{q-1} \zeta^{j(s-r)} = q$ if $s = r$. Hence, for $z \in \D \setminus \{0\}$, $F_r(z^q) = 0$. Then, $z \mapsto z^q$ is surjective on $\D \setminus \{0\}$, so $F_r = 0$ on $\D \setminus \{0\}$, and on $\D$ by continuity, so that the uniqueness part is proved. Moreover,
    \[ z^s F_s(z^q) = \frac 1q \sum_{j=0}^{q-1}\zeta^{-js}f(\zeta^j z). \]
    The inverse map $(F_s)\mapsto\sum_sz^{s}F_s(z^{q})$ is continuous and bijective between Fréchet spaces, so it is an isomorphism by the open mapping theorem. \medskip

    Write $m(z) = \sum_{t < q} z^{t} m_t(z^{q})$. Since $(\zeta z)^{q} = z^{q}$,
    \[ (\W f)(z) = \sum_{s,t < q} \zeta^{s} \, z^{s+t} \, m_t(z^{q}) \, F_s(z^{q}). \]
    
    Writing $u = z^{q}$ and replacing $z^{s+t}$ by $z^{s+t-q}u$ when $s+t \ge q$, we see that $\W$ corresponds to $M_A$, where $A(u)_{r,s} = \zeta^{s} m_{r-s}(u)$ if $s \le r$ and $A(u)_{r,s} = \zeta^{s}u \, m_{q+r-s}(u)$ if $s > r$. In particular, the diagonal entries of $A(u)$ are $\zeta^{s} m_0(u)$, $0 \le s < q$. \medskip

    Since $\W^{\,q} = M_\mu$ and $\mu(z) F_s(z^{q}) z^{s} = z^{s} \, \nu(u) F_s(u)$, the operator $M_{A^{q}}$ is multiplication by $\nu I_q$; applying it to constant vectors gives $A(u)^{q} = \nu(u) I_q$. For $1 \le k \le q-1$,
    \[ \W^{\,k} = W_{m_{(k)}, R_{k\theta}}, \qquad m_{(k)} = \prod_{i<k} (m \circ R_\theta^{[i]}). \]
    
    The computation above, with $m$ replaced by $m_{(k)}$ and $\zeta$ by $\zeta^{k}$, shows that the diagonal entries of $A(u)^{k}$ are $\zeta^{ks}(m_{(k)})_0(u)$. Hence $\operatorname{tr}A(u)^{k} = (m_{(k)})_0(u) \sum_{s<q} \zeta^{ks} = 0$, since $\zeta^{k}\neq1$ is a $q$-th root of unity. Moreover $\operatorname{tr}A(u)^{q}=q\,\nu(u)$. By Newton's identities, the elementary symmetric functions $e_1,\dots,e_{q-1}$ of the eigenvalues of $A(u)$ vanish and $e_q=(-1)^{q-1}\nu(u)$, that is, $\chi_{A(u)}(X)=X^{q}-\nu(u)$.
\end{proof}

In this matrix model, the powers of $\W$ correspond to the powers of $A$, and the identity $A(u)^{q}=\nu(u)I_q$ explains the role of the function $\nu$. Cyclicity is then characterised as follows.

\begin{theorem}\label{thm:rational}
    Let $\varphi = R_\theta$ with $\theta/2\pi = p/q$ as above, and let $m \not\equiv 0$.
    \begin{enumerate}[label=\textup{(\alph*)}]
        \item If $\nu$ is not injective, $\W$ is not cyclic.
        \item If $m$ has either no zero, or exactly one zero, which is simple, then $\W$ is cyclic if and only if $\nu$ is injective. It is never supercyclic.
        \item If $q=1$, that is, $\varphi=\mathrm{id}$, then $\W=M_m$ is cyclic if and only if $m$ is injective.
    \end{enumerate}
\end{theorem}

\begin{proof}
    By Lemma~\ref{lem:matrix}, we may replace $\W$ by $M_A$ on $\Hol(\D)^{q}$. The closed linear span of the orbit of $F\in\Hol(\D)^{q}$ is the closure of $\{P(A)F:\ P\text{ polynomial}\}$.

    \begin{enumerate}[label=\textup{(\alph*)}]
        \item Suppose that $\nu(u_1) = \nu(u_2)$ with $u_1 \neq u_2$. By Lemma~\ref{lem:matrix}, the complex-valued matrices $A(u_1)$ and $A(u_2)$ have the same characteristic polynomial, hence a common eigenvalue $\lambda_*$. Let $\ell_1,\ell_2$ be row vectors with $\ell_iA(u_i)=\lambda_*\ell_i$, $\ell_i\neq0$, and define $\Lambda_i(F)=\ell_iF(u_i)$. The functionals $\Lambda_1,\Lambda_2$ are continuous and linearly independent, since $u_1\neq u_2$, and $\Lambda_i(P(A)F)=P(\lambda_*)\Lambda_i(F)$ for every polynomial $P$. Given $F$, the functional $\Lambda_2(F)\Lambda_1-\Lambda_1(F)\Lambda_2$, or $\Lambda_1$ if $\Lambda_1(F)=\Lambda_2(F)=0$, is non-zero and vanishes on $\{P(A)F : P \text{ polynomial}\}$. Hence no $F$ is cyclic. \medskip

        \item Necessity follows from (a), and $\W$ is never supercyclic by Proposition~\ref{prop:nonSC}(b). It remains to show that $\W$ is cyclic when $\nu$ is injective. We treat here the case of a zero-free weight. The case of a weight with one simple zero requires a finer study of $A(u)$ at the zero of $\nu$; it is completed in Subsection~\ref{subsec:rational-one-zero}. \medskip

        Suppose that $m$, hence $\nu$, has no zero, and that $\nu$ is injective. Let $\varrho \in \Hol(\D)$ be a $q$-th root of $\nu$, which exists since $\D$ is simply connected, and $\omega = e^{2i\pi/q}$. By Lemma~\ref{lem:matrix}, the eigenvalues of $A(u)$ are the $q$ distinct numbers $\varrho_j(u) = \omega^{j} \varrho(u)$, $0 \le j < q$, so $A(u)$ is diagonalisable and the spectral projections
        \[ P_j(u) = \prod_{i\neq j}
            \frac{A(u) - \varrho_i(u) I_q}{\varrho_j(u) - \varrho_i(u)} \]
        depend holomorphically on $u$; $P_j(u)$ is the projection onto the eigenline $\ker(A(u) - \varrho_j(u)I_q)$ along the other eigenlines. \medskip

        Fix $j \in \{0, \cdots, q-1\}$. Since $P_j^{2} = P_j$, every column $y$ of $P_j$ satisfies $P_j y = y$. Hence,
        \[ \; \qquad \forall u \in \D, \quad y(u) = 0 \quad \text{ or } \quad A(u)y(u) = \varrho_j(u) y(u). \]
        Choose a column $y \not\equiv 0$. Its zero set $S$ is discrete in $\D$, since it is contained in the zero set of a component of $y$ that is not identically zero. For $s\in S$, let $k_s\ge1$ be the smallest order of vanishing at $s$ of the components of $y$. By Theorem~\ref{thm:W}, there is $d\in\Hol(\D)$ whose zeros are exactly the points $s\in S$, of order $k_s$. Then $v_j=y/d$ is holomorphic on $\D$ and vanishes nowhere, and $P_jv_j=v_j$ on $\D\setminus S$, hence everywhere by continuity. Thus,
        \[ \forall u \in \D, \quad A(u)v_j(u) = \varrho_j(u)v_j(u) \quad \text{ and } \quad v_j(u) \neq 0. \]

        The matrix $V(u) = (v_0(u),\dots,v_{q-1}(u))$ is invertible for every $u$, since its columns are eigenvectors for distinct eigenvalues, so $V^{-1}$ has holomorphic entries and every $G\in\Hol(\D)^{q}$ can be written $G=\sum_jc_jv_j$ with $c_j\in\Hol(\D)$. \medskip

        Let $F = \sum_{j=0}^{q-1} v_j$. Every polynomial can be written $P(X) = \sum_{r=0}^{q-1} X^{r} p_r(X^{q})$ with polynomials $p_r$, and then
        \[ \; \qquad P(A)F = \sum_{j=0}^{q-1} P(\varrho_j) \, v_j 
        = \sum_{j=0}^{q-1} \left(\sum_{r=0}^{q-1} \omega^{jr} \varrho^{r} \, p_r(\nu) \right) v_j. \]
        Since $\nu$ is injective, $\{p(\nu) : p \text{ polynomial}\}$ is dense in $\Hol(\D)$ by Lemma~\ref{lem:runge}. The map
        \[ \Theta : (H_r)_{r=0}^{q-1} \mapsto \sum_{j=0}^{q-1} \left(\sum_{r=0}^{q-1} \omega^{jr} \varrho^{r} H_r\right)v_j \]
        is continuous on $\Hol(\D)^{q}$, so the closure of $\{P(A)F : P \text{ polynomial}\}$ contains $\Theta(\Hol(\D)^{q})$. Finally, $\Theta$ is onto: given $c_j \in \Hol(\D)$, by the inversion formula for the discrete Fourier transform,
        \[ \; \qquad \forall r \in \{0, \cdots, q-1\}, \; H_r = \frac {\varrho^{-r}}q \sum_{j=0}^{q-1} \omega^{-jr} c_j \implies
           \sum_{r=0}^{q-1} \omega^{jr} \varrho^{r} H_r = c_j. \]
        Hence $F$ is cyclic. \medskip

        \item If $q=1$, then $\nu=m$; necessity follows from (a). If $m$ is injective, then the set $\{P(M_m)\one\} = \{P \circ m\}$ is dense by Lemma~\ref{lem:runge}, so $\one$ is cyclic. \qedhere
    \end{enumerate}
\end{proof}

The examples below show that both situations of Theorem~\ref{thm:rational} occur, even for $\theta=\pi$.

\begin{example}\leavevmode
    \begin{enumerate}[label=\textup{(\arabic*)}]
        \item If $m \equiv 1$ and $q \ge 2$, then $\nu \equiv 1$, and $C_{R_\theta}$ is not cyclic. Indeed, $C_{R_\theta}^{q} = I$.
        \item If $\theta = \pi$ and $m(z) = e^{z}$, then $\mu(z) = e^{z} e^{-z} = 1$, so $\nu \equiv 1$ and $\W^{2}=I$. \\
        Hence, $\W$ is not cyclic.
        \item If $\theta = \pi$ and $m(z) = e^{z^{2}}$, then $\nu(u) = e^{2u}$ is injective on $\D$, so $\W$ is cyclic. In the proof, $A(u) = \operatorname{diag}(e^{u},-e^{u})$, $v_0 = (1,0)$, $v_1 = (0,1)$, and $F = v_0+v_1$ corresponds to the cyclic vector $1+z$.
    \end{enumerate}
\end{example}

\subsection{Weights with one simple zero}\label{subsec:rational-one-zero} \;

We keep the notation of the previous subsection, and we assume that $m$ has exactly one zero $z_0 \in \D$, which is simple. We complete the proof of Theorem~\ref{thm:rational}(b) in this case. The holomorphic eigenvectors used for zero-free weights are no longer available, since the eigenvalues of $A(u)$ collide where $\nu$ vanishes. We show that $A(u)$ nevertheless remains non-derogatory there, in the following sense, and we construct a holomorphic field of cyclic vectors through a Jordan chain.

\begin{definition}\label{def:nonderogatory}
    Let $M \in M_q(\C)$. A vector $x \in \C^{q}$ is called a \emph{cyclic vector} of $M$ if $\{x, Mx, \dots, M^{q-1}x\}$ is a basis of $\C^{q}$. The matrix $M$ is \emph{non-derogatory} if every eigenvalue of $M$ has geometric multiplicity one. The following classical properties are equivalent:
    \begin{enumerate}[label=\textup{(\roman*)}]
        \item $M$ is non-derogatory;
        \item the Jordan form of $M$ has exactly one Jordan block for each eigenvalue;
        \item the minimal polynomial of $M$ equals its characteristic polynomial;
        \item $M$ has a cyclic vector.
    \end{enumerate}
\end{definition}

Non-derogatory matrices should not be confused with diagonalisable ones: the identity matrix $I_2$ is diagonalisable but not non-derogatory, while the nilpotent Jordan block $\bigl(\begin{smallmatrix} 0 & 1 \\ 0 & 0 \end{smallmatrix}\bigr)$ is non-derogatory but not diagonalisable. A matrix is both diagonalisable and non-derogatory if and only if its eigenvalues are pairwise distinct. In the present situation, we shall see that $A(u)$ has $q$ distinct eigenvalues except at the unique zero $u_0$ of $\nu$ (Lemma~\ref{lem:nu-zero}), where $A(u_0)$ is a non-zero nilpotent matrix: it is non-derogatory but not diagonalisable, which is why the eigenvector basis used for zero-free weights has to be replaced by a Jordan chain at $u_0$.

\begin{lemma}\label{lem:nu-zero}
    The function $\nu$ has exactly one simple zero in $\D$, at $u_0 = z_0^{q}$.
\end{lemma}

\begin{proof}
    The factor $m(\zeta^{k}z)$ has a single zero, at $\zeta^{-k} z_0$, which is simple. If $z_0 \neq 0$, the points $\zeta^{-k} z_0$, $0 \le k < q$, are distinct, so $\mu$ has exactly $q$ zeros, all simple, and they all lie over $u_0 = z_0^{q}$. Thus $\nu$ vanishes only at $u_0$, and differentiating $\mu(z) = \nu(z^{q})$ at $z_0$ gives $\mu'(z_0) = q z_0^{q-1} \nu'(u_0)$, so $\nu'(u_0) \neq 0$. If $z_0 = 0$, $\mu$ has a zero of order exactly $q$ at $0$ and no other zero, so $\nu$ has a simple zero at $0$ and no other zero.
\end{proof}

This allows us to describe the matrices $A(u)$ at every point of $\D$, including the point $u_0$ where all their eigenvalues coincide.

\begin{lemma}\label{lem:nonderogatory}
    For every $u \in \D$, the matrix $A(u)$ is non-derogatory in the sense of Definition~\ref{def:nonderogatory}. More precisely, $A(u)$ has $q$ distinct eigenvalues if $u \neq u_0$, and $A(u_0)$ is nilpotent with a one-dimensional kernel.
\end{lemma}

\begin{proof}
    If $u \neq u_0$, then $\nu(u) \neq 0$ and the eigenvalues of $A(u)$ are the $q$ distinct $q$-th roots of $\nu(u)$. At $u_0$, $A(u_0)$ is nilpotent since $\chi_{A(u_0)} = X^{q}$; we compute its kernel. \medskip

    \emph{Case $z_0 \neq 0$.} Let $z_j = \zeta^{j} z_0$, $0 \le j < q$, be the $q$ points with $z_j^{q} = u_0$. The map 
    \[ F \mapsto (f(z_j))_{j=0}^{q-1} 
        = \left(\sum_{s=0}^{q-1} z_j^{s} F_s(u_0)\right)_{j=0}^{q-1} \]
    is given by the matrix $(z_0^{s} \zeta^{js})_{j,s=0}^{q-1}$, which is invertible since $z_0\neq0$. Since
    \[ (\W f)(z_j) = m(z_j)f(\zeta z_j) = m(z_j)f(z_{j+1}), \]
    with indices modulo $q$, $A(u_0)$ becomes in these coordinates the weighted cyclic shift
    \[ S : (x_j)_{j=0}^{q-1} \longmapsto 
        \bigl(m(z_j)\,x_{j+1}\bigr)_{j=0}^{q-1}. \]
    Its weights satisfy $m(z_0) = 0$ and $m(z_j) \neq 0$ for $j \neq 0$, since $m$ has no other zero. If $Sx = 0$, then $x_{j+1} = 0$ for $1 \le j \le q-1$, that is, $x_2 = \dots = x_{q-1} = x_0 = 0$, while $x_1$ is free. So $\ker S$ is one-dimensional. \medskip

    \emph{Case $z_0 = 0$.} By the formula obtained in the proof of Lemma~\ref{lem:matrix}, $A(0)$ is lower triangular, with diagonal entries $\zeta^{s}m_0(0)=\zeta^{s}m(0)=0$ and subdiagonal entries $\zeta^{s}m_1(0)=\zeta^{s}m'(0)\neq0$. Such a matrix has rank $q-1$.
\end{proof}

Since non-derogatory matrices are exactly those having a cyclic vector, each matrix $A(u)$ has a cyclic vector. The key point is that these cyclic vectors can be chosen to depend holomorphically on $u$, including at $u_0$.

\begin{lemma}[a holomorphic field of cyclic vectors]\label{lem:cyclic-field}
    Assume that $\nu$ is injective. There is $F \in \Hol(\D)^{q}$ such that, for every $u \in \D$, $F(u)$ is a cyclic vector of $A(u)$, that is, the Krylov matrix
    \[ K_F(u)=\bigl(F(u), \ A(u)F(u), \ \dots, \ A(u)^{q-1}F(u)\bigr) \]
is invertible.
\end{lemma}

\begin{proof}
    Let $\Omega = \{x \in \C : x^{q} \in \nu(\D)\}$. Since $\nu(\D)$ is open, connected and contains $0 = \nu(u_0)$, $\Omega$ is open and connected: every $x \in \Omega$ is joined to $0$ by lifting, through $x \mapsto x^{q}$, a path in $\nu(\D)$ from $x^{q}$ to $0$ which meets $0$ only at its endpoint. The map $x \mapsto \varsigma(x) = \nu^{-1}(x^{q})$ is holomorphic from $\Omega$ to $\D$, and $x$ is an eigenvalue of $A(\varsigma(x))$, since $x^{q}=\nu(\varsigma(x))$. \medskip

    For $x \in \Omega$, the complex matrix $xI_q - A(\varsigma(x))$ has rank $q-1$ by Lemma~\ref{lem:nonderogatory}; its adjugate is therefore a non-zero matrix of rank one, whose columns lie in $\ker(xI_q - A(\varsigma(x)))$. Choose a column $y$ of this adjugate which is not identically zero on $\Omega$. The common zeros of its components form a discrete subset $Z$ of $\Omega$. By Theorem~\ref{thm:W}, applied on the open set $\Omega$, there is $d \in \Hol(\Omega)$ whose zeros are exactly the points of $Z$, with the minimal order of vanishing of the components of $y$. Then $v=y/d$ is holomorphic on $\Omega$, vanishes nowhere, and
    \begin{equation}\label{eq:eigenfield}
        A(\varsigma(x)) \, v(x) = x \, v(x) \qquad (x \in \Omega). \medskip
    \end{equation}

    Write $v(x) = \sum_{n \ge 0} v_n x^{n}$ near $0$, with $v_0 \neq 0$. Since $\varsigma(x)$ is a holomorphic function of $x^{q}$ with $\varsigma(0) = u_0$, we have 
    \[ A(\varsigma(x)) = A(u_0) + x^{q}B(x) \text{ near } 0, \quad B \text{ holomorphic}. \]
    Comparing the coefficients of $x^{k}$, $0 \le k \le q-1$, in \eqref{eq:eigenfield} gives
    \[ A(u_0) v_0 = 0, \qquad
        A(u_0) v_k = v_{k-1} \quad (1 \le k \le q-1). \]
    Hence $v_0, \dots, v_{q-1}$ is a Jordan chain of $A(u_0)$. These vectors are linearly independent: if $\sum c_k v_k = 0$ and $k_0$ is the largest index with $c_{k_0} \neq 0$, applying $A(u_0)^{k_0}$ gives $c_{k_0} v_0 = 0$. In particular, $v_{q-1}$ is a cyclic vector of $A(u_0)$. \medskip

    For $u \neq u_0$, let $x_0, \dots, x_{q-1}$ be the $q$ distinct $q$-th roots of $\nu(u)$. They lie in $\Omega$ and $\varsigma(x_j) = u$. Set
    \[ F(u) = \frac 1q \sum_{j=0}^{q-1} x_j^{\,1-q} \, v(x_j) 
        \qquad (u \neq u_0). \]
    Near any $u_1 \neq u_0$, the roots can be written $x_j = \omega^{j} x_*(u)$, with $\omega = e^{2i\pi/q}$ and $x_*$ a local holomorphic $q$-th root of $\nu$; the expression is symmetric in the $x_j$, so $F$ is holomorphic on $\D \setminus \{u_0\}$. Near $u_0$, if $|\nu(u)|$ is small enough, all the $x_j$ lie in the disc of convergence of $\sum v_n x^{n}$, and
    \[ F(u) = \sum_{n \ge 0} v_n \, \frac 1q \sum_{j=0}^{q-1} x_j^{\,n+1-q} = \sum_{k \ge 0} v_{q-1+kq} \, \nu(u)^{k}, \]
    because $q^{-1}\sum_{j=0}^{q-1} x_j^{N}$ equals $x_*^{N}$ if $q$ divides $N$ and $0$ otherwise. This expression is holomorphic near $u_0$, so $F$ extends to $F\in\Hol(\D)^{q}$, with $F(u_0)=v_{q-1}$. \medskip

    At $u_0$, $F(u_0) = v_{q-1}$ is cyclic for $A(u_0)$. For $u \neq u_0$, we write $F(u) = \sum_{j=0}^{q-1} c_j v(x_j)$ with $c_j = x_j^{1-q}/q \neq 0$, and the vectors $v(x_j)$ are eigenvectors of $A(u)$ for the distinct eigenvalues $x_j$. Thus
    \[
    K_F(u)=\bigl(v(x_0),\dots,v(x_{q-1})\bigr)\cdot\operatorname{diag}(c_j)\cdot\bigl(x_j^{\,r}\bigr)_{j,r=0}^{q-1},
    \]
    a product of three invertible matrices.
\end{proof}

\begin{proof}[End of the proof of Theorem~\ref{thm:rational}(b)]
    Let $m$ have exactly one zero in $\D$, which is simple. By the first part of the proof, it remains to show that $\W$ is cyclic when $\nu$ is injective. Assume that $\nu$ is injective, and let $F$ be given by Lemma~\ref{lem:cyclic-field}. We work with $M_A$ on $\Hol(\D)^{q}$. Every polynomial can be written $P(X)=\sum_{r=0}^{q-1} X^{r} p_r(X^{q})$, and since $A^{q} = \nu I_q$,
    \[ P(A)F = \sum_{r=0}^{q-1} p_r(\nu) \, A^{r} F. \]
    
    Since $\nu$ is injective, $\{p(\nu) : p \text{ polynomial}\}$ is dense in $\Hol(\D)$ by Lemma~\ref{lem:runge}, and the map $(H_r)_{r=0}^{q-1} \mapsto \sum_{r=0}^{q-1} H_r A^{r} F$ is continuous. Hence the closure of the set $\{P(A)F : p \text{ polynomial}\}$ contains every function $\sum_{r=0}^{q-1} H_r A^{r} F = K_F \, H$, $H = (H_r) \in \Hol(\D)^{q}$. Since $\det K_F$ has no zero, $K_F^{-1}$ has holomorphic entries, and every $G\in\Hol(\D)^{q}$ equals $K_F(K_F^{-1}G)$. Hence $F$ is a cyclic vector of $M_A$.
\end{proof}

\begin{remark}[a scalar model]\label{rem:scalar-model}
    Assume that $\nu$ is injective, and let $F$ be the cyclic vector constructed above. If $m$ has no zero, 
    \[ F = \sum_{j=0}^{q-1} v_j \quad \text{and} \quad
        K_F(u) = V(u)\bigl(\varrho_j(u)^{r}\bigr)_{j,r=0}^{q-1}. \]
    
    If $m$ has one simple zero, $F$ is given by Lemma~\ref{lem:cyclic-field}. In both cases, $K_F(u)$ is invertible for every $u\in\D$. Let $\Omega = \{x \in \C : \ x^{q} \in \nu(\D)\}$ and $u(x) = \nu^{-1}(x^{q})$ for $x \in \Omega$. Then $\W$ is similar to the multiplication by $x$ on $\Hol(\Omega)$, and $F$ corresponds to the constant function $1$. \medskip

    Indeed, every $G \in \Hol(\D)^{q}$ can be written uniquely as $G = \sum_{r=0}^{q-1} H_r A^{r} F$, with $(H_r)_r = K_F^{-1} G \in \Hol(\D)^{q}$. Set
    \[ (\Psi G)(x) = \sum_{r=0}^{q-1} H_r(u(x)) \, x^{r} \qquad
        (x \in \Omega). \]
        
    Since $A^{q} = \nu I_q$, we have $AG = \nu H_{q-1} F + \sum_{r=1}^{q-1} H_{r-1} A^{r} F$, and $x^{q} = \nu(\varsigma(x))$ gives $\Psi(AG) = x \, \Psi(G)$. Conversely, let $h \in \Hol(\Omega)$ and $\omega = e^{2i\pi/q}$. The set $\Omega$ is invariant under $x \mapsto \omega x$, and
    \[ h_r(x) = \frac 1q \sum_{j=0}^{q-1} \omega^{-jr} h(\omega^{j}x) \quad
        \implies \quad h = \sum_{r=0}^{q-1} h_r \quad \text{and} \quad
        h_r(\omega x) = \omega^{r} h_r(x). \]
    Hence $h_r(x) = x^{r} k_r(x^{q})$ with $k_r$ holomorphic on $\nu(\D) \setminus \{0\}$; if $0 \in \nu(\D)$, $k_r$ extends holomorphically to $0$, because the Taylor expansion of $h_r$ at $0$ only contains the powers $x^{n}$ with $n \equiv r \pmod q$. Thus $h = \Psi G$ with $H_r = k_r \circ \nu$, and $\Psi$ is a continuous bijection $\Hol(\D)^{q}\to\Hol(\Omega)$, hence an isomorphism by the open mapping theorem. Combined with Lemma~\ref{lem:matrix}, this gives the claim.
\end{remark}

For $q=2$, everything can be made explicit, and one obtains simple cyclic vectors.

\begin{example}\label{ex:rational-one-zero}
    Let $\theta=\pi$ ($q=2$) and write $m(z)=m_0(z^{2})+z\,m_1(z^{2})$. Then
    \[ A(u) = \begin{pmatrix} m_0(u) & -u \, m_1(u) \\
        m_1(u) & -m_0(u) \end{pmatrix}, \qquad
        \nu(u) = m_0(u)^{2} - u \, m_1(u)^{2}. \]
    \begin{enumerate}[label=\textup{(\arabic*)}]
        \item The constant field $F = (1,0)$, which corresponds to $f\equiv1$, satisfies $\det K_F=m_1$. So, as soon as $\nu$ is injective and $m_1$ has no zero, $\one$ is cyclic. \medskip
        
        \item Let $m(z) = (z-z_0) \, e^{\varepsilon z^{2}}$ with $z_0 \in \D$ and $0 < |\varepsilon| \le 1/8$. Then $m_1(u) = e^{\varepsilon u}$ and $\nu(u) = (z_0^{2}-u) \, e^{2\varepsilon u}$. For $u \in \D$,
        \[ -\nu'(u) = e^{2\varepsilon u} \big(1-2\varepsilon(z_0^{2}-u)\big), \quad |\operatorname{arg}e^{2\varepsilon u}| \le \frac 14, \quad |2\varepsilon(z_0^{2}-u)| \le \frac 12, \]
        so that $|\operatorname{arg}(-\nu'(u))| \le 1/4 + \pi/6 < \pi/2$. By the Noshiro--Warschawski theorem (see \cite[Chap.~2]{Du}), $\nu$ is injective, and $\W$ is cyclic with cyclic vector $\one$. This example is not covered by the factorisation principle of Proposition~\ref{prop:model}: $\eta = e^{\varepsilon z^{2}}$ is not of the form $c \, F/(F\circ R_\pi)$, since the equation $v(z) -v(-z) = \varepsilon z^{2}$ has no solution (its left-hand side is odd). \medskip
        
        \item Let $m(z) = (z-z_0) \, e^{z^{2}}$ with $|z_0|^{2} < 1/2$. Then $\nu(u) = (z_0^{2}-u)e^{2u}$ has a critical point at $u_* = z_0^{2} - \frac 12 \in \D$, so it is not injective, and $\W$ is not cyclic.
    \end{enumerate}
\end{example}

\section{Elliptic automorphisms of irrational angle}\label{sec:irrational}

Let $\varphi$ be an elliptic automorphism conjugate to a rotation $R_\theta$ with $\theta/2\pi \notin \Q$. By \eqref{eq:conj-aut}, we first assume that $\varphi = R_\theta$, and we write $\zeta = e^{i\theta}$. The numbers $\zeta^{n}$, $n \ge 0$, are pairwise distinct. Throughout this section, we assume that
\begin{equation}\label{eq:arith}
    \lim_{n\to\infty} |1-\zeta^{n}|^{1/n} = 1.
\end{equation}
Since $|1-\zeta^{n}| \le 2$, we always have $\limsup |1-\zeta^{n}|^{1/n} \le 1$, so \eqref{eq:arith} means that $|1-\zeta^{n}|$ does not decay exponentially along any subsequence. By Proposition~\ref{prop:nonSC}(b), $\W$ is never supercyclic, and only cyclicity has to be studied.

\begin{remark}\label{rem:arith}
    Condition \eqref{eq:arith} holds for almost every $\theta$. Indeed,
    \[ |1-\zeta^{n}| = 2|\sin(n\theta/2)| 
        \ge 4\operatorname{dist}(n\theta/2\pi,\Z). \]
    \begin{itemize}[label=\sbt]
        \item If $\theta/2\pi$ is Diophantine, that is, $\operatorname{dist}(n\theta/2\pi,\Z) \ge C n^{-\tau}$ for some $C, \tau > 0$ and all $n \ge 1$, then $|1-\zeta^{n}| \ge 4 C n^{-\tau}$, and \eqref{eq:arith} follows; almost every real number is Diophantine \cite{Kh}. \medskip

        \item Condition \eqref{eq:arith} also holds when $\theta/2\pi$ is a Brjuno number. Indeed, let $(p_k/q_k)$ be the convergents of the continued fraction of $\theta/2\pi$. Then $(\log q_{k+1})/q_k \to 0$, and, for $q_k \le n < q_{k+1}$, $\operatorname{dist}(n\theta/2\pi,\Z) \ge \operatorname{dist}(q_k\theta/2\pi,\Z) \ge 1/(2q_{k+1})$ \cite[Chaps.~I--II]{Kh}, so that $\frac 1n \log|1-\zeta^{n}| \ge -(\log q_{k+1})/q_k$.
    \end{itemize}
\end{remark}

Under \eqref{eq:arith}, the functional equation \eqref{eq:cohom} can be solved coefficient by coefficient.

\begin{lemma}\label{lem:cohom-rot}
    Assume \eqref{eq:arith}, and let $g = \sum g_n z^n \in \Hol(\D)$ with $g(0) = 0$. Then
    \[ v(z) = \sum_{n \ge 1} \frac{g_n}{1-\zeta^{n}} \, z^{n} \]
    defines a function $v \in \Hol(\D)$, and $v - (v \circ R_\theta) = g$.
\end{lemma}

\begin{proof}
    Since $\limsup |g_n|^{1/n} \le 1$ and $|1-\zeta^{n}|^{-1/n} \to 1$, the series has radius of convergence at least $1$, by the Cauchy--Hadamard formula. For $n \ge 1$, the $n$-th Taylor coefficient of $v - (v \circ R_\theta)$ is $g_n$, and both sides vanish at $0$.
\end{proof}

The cyclic vectors of $C_{R_\theta}$ can be described completely, thanks to the F.~and M.~Riesz theorem.

\begin{proposition}\label{prop:riesz}
    Let $\theta/2\pi \notin \Q$. A function $F \in \Hol(\D)$ is cyclic for $C_{R_\theta}$ if and only if all its Taylor coefficients $F_k$, $k \ge 0$, are non-zero.
\end{proposition}

\begin{proof}
    If $F_N = 0$, the closed hyperplane $\{f : f_N = 0\}$ is invariant under $C_{R_\theta}$, since $(C_{R_\theta}f)_N = \zeta^{N} f_N$, and it contains $F$. So $F$ is not cyclic. \medskip
    
    Conversely, assume $F_k \neq 0$ for all $k$, and let $\ell$ be a continuous linear functional on $\Hol(\D)$ vanishing on $\{C_{R_\theta}^{\,n} F : n \ge 0\}$. By continuity, there are $C > 0$ and $\rho < 1$ such that for every $f \in \Hol(\D)$,
    \[ |\ell(f)| \le C \sup_{|z| \le \rho} |f(z)|, \]
    so $\varphi_k := \ell(z^{k})$ satisfies $|\varphi_k| \le C\rho^{k}$, and $\ell(f) = \sum_{k \ge 0} f_k \varphi_k$, since Taylor series converge in $\Hol(\D)$. Choose $s \in (\rho,1)$. Since $|F_k| \le C_s s^{-k}$, the sequence $(F_k \varphi_k)$ is summable, and $\mu = \sum_{k \ge 0} F_k \varphi_k \, \delta_{\zeta^{k}}$ is a complex Borel measure on $\T$. For every $n \ge 0$,
    \[ \int_{\T} \xi^{n} \, {\rm d}\mu(\xi) 
        = \sum_{k \ge 0} F_k \varphi_k \zeta^{kn} \]
    
    By the F.~and M.~Riesz theorem \cite[Thm~17.13]{Ru}, applied to the image of $\mu$ under $\xi \mapsto \bar\xi$, the measure $\mu$ is absolutely continuous with respect to the Lebesgue measure. Being purely atomic, $\mu = 0$. Since the points $\zeta^{k}$ are pairwise distinct, $F_k \varphi_k = 0$, hence $\varphi_k = 0$ for all $k \ge 0$, and $\ell = 0$. By the Hahn--Banach theorem, $F$ is cyclic.
\end{proof}

\begin{theorem}\label{thm:irrational}
    Let $\varphi = R_\theta$ with $\theta/2\pi \notin \Q$, and assume \eqref{eq:arith}.
    \begin{enumerate}[label=\textup{(\alph*)}]
        \item Let $m$ be zero-free. There is a zero-free $F \in \Hol(\D)$ such that 
        \[ \W = m(0) \, M_F C_{R_\theta} M_F^{-1}. \]
        In particular, $\W$ is cyclic and not supercyclic. Moreover, $f$ is a cyclic vector of $\W$ if and only if all the Taylor coefficients of $f/F$ are non-zero, and the cyclic vectors of $\W$ form a dense $G_\delta$-subset of $\Hol(\D)$. \medskip
        
        \item Let $m$ have exactly one zero $z_0 \in \D$, which is simple. There are $c \neq 0$ and a zero-free $F \in \Hol(\D)$ such that 
        \[ \W = M_F \, \bigl(c \, M_{z-z_0} C_{R_\theta}\bigr) \, M_F^{-1}. \]
        The function $F$ is a cyclic vector of $\W$, with
        \[ \W^{\,n}F = c^{n} F \prod_{j=0}^{n-1} (\zeta^{j}z-z_0) 
            \qquad (n \ge 0), \]
        and $\W$ is not supercyclic.
    \end{enumerate}
\end{theorem}

\begin{proof}
    We apply the factorisation principle of Subsection~\ref{subsec:model} with $\kappa(z) = z$ and $\Phi(w) = \zeta w$, as in Remark~\ref{rem:cohom}; the functional equation \eqref{eq:cohom} is solved by Lemma~\ref{lem:cohom-rot}.

    \begin{enumerate}[label=\textup{(\alph*)}]
        \item Write $m = m(0) \, e^{g}$ with $g(0) = 0$, let $v$ be given by Lemma~\ref{lem:cohom-rot}, and let $F = e^{v}$. Then $m = m(0) F/(F \circ R_\theta)$, and Proposition~\ref{prop:model} gives 
        \[ \W = M_F V M_F^{-1}, \qquad V = m(0) \, C_{R_\theta}. \]
        Since $\zeta$ is not a root of unity and $|\zeta|=1$, part (b) of Proposition~\ref{prop:model} shows that $\W$ is cyclic, and $\W$ is not supercyclic by Proposition~\ref{prop:nonSC}(b). \medskip
        
        The cyclic vectors of $\W$ are the images under $M_F$ of those of $C_{R_\theta}$, since multiplying an operator by $m(0)\neq0$ does not change its cyclic vectors. By Proposition~\ref{prop:riesz}, $f$ is cyclic for $\W$ if and only if all the Taylor coefficients of $f/F$ are non-zero. For each $N \ge 0$, the set of $f$ such that the $N$-th Taylor coefficient of $f/F$ is non-zero is the complement of a closed hyperplane, hence open and dense; by the Baire category theorem, their intersection is a dense $G_\delta$-subset of $\Hol(\D)$. \medskip

        \item As in Remark~\ref{rem:cohom}, with $\varepsilon = 1$ and $a = z_0$, the function $\eta = m/(z-z_0)$ is holomorphic and zero-free. Let $c = \eta(0)$, write $\eta = c \, e^{g}$ with $g(0) = 0$, let $v$ be given by Lemma~\ref{lem:cohom-rot}, and let $F = e^{v}$. Then 
        \[ m = c \,(z-z_0) \, \frac{F}{(F \circ R_\theta)}, \]
        and Proposition~\ref{prop:model}(a) shows that $F$ is cyclic for $\W = M_F \, (c\,M_{z-z_0}C_{R_\theta}) \, M_F^{-1}$. The formula for $\W^{\,n} F$ is $\W^{\,n} F = F \, Q_n$, with
        \[ Q_n(X) = c^{n}\prod_{j=0}^{n-1} (\zeta^{j}X-z_0), \]
        as in the proof of Proposition~\ref{prop:model}. Finally, $\W$ is not supercyclic by Proposition~\ref{prop:nonSC}(a). \qedhere
    \end{enumerate}
\end{proof}

We now return to a general elliptic automorphism.

\begin{corollary}\label{cor:irrational-general}
    Let $\varphi$ be an elliptic automorphism with fixed point $\beta \in \D$ and $\varphi'(\beta) = e^{i\theta}$, where $\theta/2\pi \notin \Q$ and \eqref{eq:arith} holds. Let $m$ have either no zero, or exactly one zero, which is simple. Then $\W$ is cyclic and not supercyclic. If $m$ has no zero, then $\W$ is similar to $m(\beta) \, C_\varphi$, and its cyclic vectors form a dense $G_\delta$-subset of $\Hol(\D)$.
\end{corollary}

\begin{proof}
    Let $\psi$ be an automorphism of $\D$ with $\psi(0) = \beta$. Then $\psi^{-1} \circ \varphi \circ \psi$ is an automorphism fixing $0$, hence a rotation by the Schwarz lemma, and its derivative at $0$ is $\varphi'(\beta) = e^{i\theta}$ by the chain rule, so $\psi^{-1} \circ \varphi \circ \psi = R_\theta$. By \eqref{eq:conj-aut},
    \begin{itemize}[label=\sbt]
        \item $\W = C_\psi^{-1} \, W_{m \circ \psi, R_\theta} \, C_\psi$,
        \item $m \circ \psi$ has as many zeros as $m$, with the same multiplicities,
        \item $(m \circ \psi)(0) = m(\beta)$. 
    \end{itemize}
    
    Theorem~\ref{thm:irrational} applies to $W_{m \circ \psi, R_\theta}$, and cyclicity, supercyclicity and the set of cyclic vectors are transported by the isomorphism $C_\psi^{-1}$. If $m$ has no zero, Theorem~\ref{thm:irrational}(a) gives $W_{m \circ \psi, R_\theta} = m(\beta) M_F C_{R_\theta} M_F^{-1}$, and \eqref{eq:conj-aut} with $m \equiv 1$ gives $C_{R_\theta} = C_\psi C_\varphi C_\psi^{-1}$. Hence $\W = m(\beta) A C_\varphi A^{-1}$ with $A = C_\psi^{-1} M_F \, C_\psi$.
\end{proof}



\begin{thebibliography}{ABCC}

\bibitem[ABCC]{ABCC}
W.~Arendt, E.~Bernard, B.~Célariès and I.~Chalendar, Spectral properties of weighted composition operators on $\Hol(\D)$ induced by rotations, \emph{Indiana Univ. Math. J.} \textbf{72} (2023), no.~5, 1789--1820.

\bibitem[ACC]{ACC}
W.~Arendt, B.~Célariès and I.~Chalendar, In Koenigs’ footsteps: diagonalization of
composition operators, \emph{J. Funct. Anal.} \textbf{278.2} (2020), Id/No 108313, p. 24.

\bibitem[B]{B}
J.~Bès, Dynamics of weighted composition operators, \emph{Complex Anal. Oper. Theory} \textbf{8} (2014), no.~1, 159--176.

\bibitem[BF]{BF}
J.~Bès and C.~Foster, Comment to: Dynamics of weighted composition operators, \emph{Complex Anal. Oper. Theory} \textbf{19} (2025), article~47.

\bibitem[BM]{BM}
F.~Bayart and \'E.~Matheron, \emph{Dynamics of Linear Operators}, Cambridge Tracts in Mathematics~179, Cambridge University Press, 2009.

\bibitem[Cow]{Cow}
C.~C. Cowen, Iteration and the solution of functional equations for functions analytic in the unit disk, \emph{Trans. Amer. Math. Soc.} \textbf{265} (1981), 69--95.

\bibitem[Du]{Du}
P.~L.~Duren, \emph{Univalent Functions}, Grundlehren der mathematischen Wissenschaften~259, Springer, New York, 1983.

\bibitem[Fo]{Fo}
O.~Forster, \emph{Lectures on Riemann Surfaces}, Graduate Texts in Mathematics~81, Springer, New York, 1981.

\bibitem[GM]{GM}
K.-G. Grosse-Erdmann and R.~Mortini, Universal functions for composition operators with non-automorphic symbol, \emph{J. Anal. Math.} \textbf{107} (2009), 355--376.

\bibitem[GP]{GP}
K.-G. Grosse-Erdmann and A.~Peris Manguillot, \emph{Linear Chaos}, Universitext, Springer, London, 2011.

\bibitem[Kh]{Kh}
A.~Ya.~Khinchin, \emph{Continued Fractions}, University of Chicago Press, 1964; reprinted by Dover, 1997.

\bibitem[O]{O}
L.~Oger, Linear dynamics of multiplication and composition operators on $\Hol(\D)$, \emph{Complex Anal. Oper. Theory} \textbf{18} (2024), no.~8, article~169.

\bibitem[Ru]{Ru}
W.~Rudin, \emph{Real and Complex Analysis}, 3rd ed., McGraw-Hill, New York, 1987.

\bibitem[Sh]{Sh}
J.~H. Shapiro, \emph{Composition Operators and Classical Function Theory}, Universitext, Springer, New York, 1993.

\bibitem[T]{T}
L.~Oger, \emph{Étude spectrale et dynamique linéaire des opérateurs de composition sur le disque et la boule unité}, PhD thesis, Université Gustave Eiffel, 2025. HAL: tel-05236930.

\end{thebibliography}
\end{document}